\documentclass[11pt]{article}

\usepackage{graphicx,epsfig,amsthm,amssymb,amsbsy,amsmath,cleveref,enumitem,setspace}
\usepackage[title]{appendix}
\usepackage{xcolor}

\newcommand{\R}{\ensuremath{\mathbb{R}}}

\newcommand{\p}{\partial}

\newcommand{\bb}[1]{\left({#1}\right)}					
\newcommand{\sq}[1]{\left[#1\right]}						
\newcommand{\cc}[1]{\left\{#1\right\}}					
\newcommand{\op}[1]{\mathcal{#1}}
\newcommand{\ord}[1]{{\cal O}\bb{#1}}					
\newcommand{\ordx}[1]{{\cal O}}					
\newcommand{\abs}[1]{\left|#1\right|}					
		
\newcommand{\sfrac}[2]{\mbox{$\frac{#1}{#2}$}}	
\newcommand{\hf}{\mbox{$\frac12$}}
\newcommand{\tr}{{\operatorname{Tr}}}

\newcommand{\ve}[1]{{\bf #1}}

\newcommand{\eps}{\varepsilon}
\newcommand{\id}{\underline{\underline{1}}}

\newcommand{\germ}[1]{#1}

\newtheorem{theorem}{Theorem}[section]
\newtheorem{lemma}[theorem]{Lemma}
\newtheorem{corollary}[theorem]{Corollary}
\newtheorem{proposition}[theorem]{Proposition}

\newtheorem{definition}{Definition}[section]

\newcommand{\sign}{\operatorname{sign}}

\usepackage{tikz}
\usepackage{ifthen}
\usetikzlibrary{calc}
\usepackage{xparse} 

\NewDocumentCommand{\circlemonomial}{ O{12pt} m m m }{
	\pgfmathtruncatemacro{\n}{#2+#3}
	\draw[#4, thick] (m-\n-#3.center) circle (#1);
}

\NewDocumentCommand{\openloop}{ O{12pt} O{22pt} m m m m }{
	\pgfmathtruncatemacro{\n}{#3+#4}
	\ifthenelse{\equal{#5}{L}}{
		\draw[semithick, #6] 
		($ (m-\maxdegree-#4.center) + (149.03:#1) + (239.03:#2) $) 
		-- ($ (m-\n-#4.center) + (149.03:#1) $) 
		arc[start angle=149.03, end angle=-30.97, radius=#1] 
		-- ($ (m-\maxdegree-#4.center) + (-30.97:#1) + (239.03:#2) $);
	}{
		\pgfmathtruncatemacro{\endk}{\maxdegree - #3}
		\draw[semithick, #6] 
		($ (m-\maxdegree-\endk.center) + (210.97:#1) + (300.97:#2) $) 
		-- ($ (m-\n-#4.center) + (210.97:#1) $) 
		arc[start angle=210.97, end angle=30.97, radius=#1] 
		-- ($ (m-\maxdegree-\endk.center) + (30.97:#1) + (300.97:#2) $);
	}
}

\NewDocumentCommand{\openwedge}{ O{12pt} O{22pt} m m m }{
	\pgfmathtruncatemacro{\n}{#3+#4}
	\pgfmathtruncatemacro{\endk}{\maxdegree - #3}
	\draw[semithick, #5] 
	($ (m-\maxdegree-#4.center) + (149.03:#1) + (239.03:#2) $) 
	-- ($ (m-\n-#4.center) + (149.03:#1) $) 
	arc[start angle=149.03, end angle=30.97, radius=#1] 
	-- ($ (m-\maxdegree-\endk.center) + (30.97:#1) + (300.97:#2) $);
}

\NewDocumentCommand{\opentrap}{ O{12pt} O{22pt} m m m m m }{
	\pgfmathtruncatemacro{\nL}{#3+#4}
	\pgfmathtruncatemacro{\nR}{#5+#6}
	\pgfmathtruncatemacro{\endkR}{\maxdegree - #5}
	
	\draw[semithick, #7] 
	($ (m-\maxdegree-#4.center) + (149.03:#1) + (239.03:#2) $) 
	-- ($ (m-\nL-#4.center) + (149.03:#1) $) 
	arc[start angle=149.03, end angle=90, radius=#1] 
	-- ($ (m-\nR-#6.center) + (90:#1) $)
	arc[start angle=90, end angle=30.97, radius=#1] 
	-- ($ (m-\maxdegree-\endkR.center) + (30.97:#1) + (300.97:#2) $);
}

\NewDocumentEnvironment{monomialgrid}{ O{4} }{
	\begin{tikzpicture}[x=1.2cm, y=1.0cm]
		\def\maxdegree{#1}
		
		\foreach \n in {0,...,\maxdegree} {
			\foreach \k in {0,...,\n} {
				\pgfmathtruncatemacro{\xpow}{\n-\k}
				\pgfmathtruncatemacro{\ypow}{\k}
				
				\ifnum\n=0
				\def\monomial{1}
				\else
				\ifnum\xpow=0 \def\xpart{} \else\ifnum\xpow=1 \def\xpart{x} \else \def\xpart{x^{\xpow}} \fi\fi
				\ifnum\ypow=0 \def\ypart{} \else\ifnum\ypow=1 \def\ypart{y} \else \def\ypart{y^{\ypow}} \fi\fi
				\def\monomial{\xpart\ypart}
				\fi
				
				\node (m-\n-\k) at (\k - \n/2, -\n) {$\monomial$};
			}
		}
		
		\foreach \k in {0,...,\maxdegree} {
			\node at (\k - \maxdegree/2, -\maxdegree - 0.7) {$\vdots$};
		}
	}{
	\end{tikzpicture}
}

\newcommand{\crefs}[2]{\cref{#1}-\ref{#2}}

\crefname{equation}{}{}
\Crefname{equation}{}{}

\def\eps{\varepsilon}

\begin{document}

\title{A catastrophe theory of vector fields}

\author{Mike R. Jeffrey\footnote{\tiny School of Engineering Mathematics and Technology, University of Bristol, Ada Lovelace Building, Bristol BS8 1TW, UK, email: mike.jeffrey@bristol.ac.uk (corresponding author)}, 
Pedro C.C.R. Pereira\footnote{\tiny Universidade Estadual Paulista (UNESP), Instituto de Bioci\^encias, Letras e Ci\^encias Exatas, S\~ao Jos\'edo Rio Preto, SP, Brasil, email: pccr.pereira@unesp.br}}

\date{\today}


\maketitle

\begin{abstract}
This paper presents a reformulation of the local bifurcation theory of vector fields that shifts the operational emphasis away from the implicit topology of flows, and towards the explicit differential geometry of the vector field itself, without losing dynamical information. We introduce a {\it geometric equivalence} that uses explicit coordinate changes and time rescalings {\it only up to} sufficient order, the $m$-jet, in a way that prioritises capturing the practical steps actually used in normal form reductions, over abstractions used to achieve theoretical completeness. The equivalence itself (essentially `$m$-jet orbital equivalence') merely encapsulates known normal form transformation methods, but allows us to organise the taxonomy of local bifurcations in planar systems into five branches based on their 1-jets: Zero (\(Z\)), Involutory (\(I\)), Nilpotent (\(N\)), Generic (\(G\)), and Oscillatory (\(O\)), with each class identified by algebraic invariants. Particular attention is paid to the corank-2 branch \(Z\), which we show extends the important class of {\it umbilics} to non-gradient vector fields, and we show how their bifurcation geometry bears a striking similarity to that of the umbilic catastrophes of gradient fields. 
\end{abstract}

\newpage
{\small
\setstretch{0.9}
\tableofcontents
\setstretch{1}
\bigskip
}
\newpage

\section{Introduction: extending the catastrophe view of vector fields}\label{sec:intro}

For models in biology, ecology and engineering, we must often ask how and where their behaviour changes as parameters vary. The theory of bifurcations answers this, and is one of the defining achievements of modern dynamical systems, but the available behaviours are represented by unrelated normal forms, case by case, and typically one or two parameters at a time \cite{gh02,k98}. 

Catastrophe theory, though a subject to 1970s controversy, promised something more direct: that all systems local to certain singularities resembled {\it universal} forms determined by a few vanishing derivatives and critical parameters \cite{t75,1977zeeman}. That promise proved unfulfilled outside fundamental fields, where, however, it provided profound insight, as in optics \cite{berry77cat,j25cat}. The difficulty lay in the fact that in most of science we have no such ideal fundamental laws (gradient systems for catastrophe theory) to rely on. 

Bifurcation theory arose to extend this reach more widely to systems governed by vector fields, but to apply it one must navigate a fragmented landscape of normal form transformations, centre manifold reductions, and topological equivalences. Much has been done to apply this computationally \cite{auto97,k99normal,matcont} and experimentally \cite{barton17ccc,sieber08expcont}, with the practical issues and assumptions of the theory assumed to be inevitable. But the earliest roots of the theory itself turn out to contain the routes to something more practical. 

Here we reframe the theory around geometric principles inspired by the theory's roots in catastrophe theory. This is not a reinvention of the theory itself --- which is rigorous without any alteration --- but an invitation to reconsider how we organise and apply it, revealing a clearer structure and a class that has been largely overlooked: the vector field umbilics. In optics the umbilics  were transformative as they were the first multi-variable catastrophe, for general dynamical systems they represent a bifurcation that only appears for coupled oscillators, such as the `coupled saddle-node' bifurcations recently studied in models of interacting systems inspired by neural coupling \cite{mackay2013,aps2026}. All the transformations and invariants are verified by symbolic code, in Python and Mathematica, provided as supplementary material.

We introduce a {\it geometric equivalence} between fields that characterises bifurcations through explicit quantities (properties of the vector field) rather than implicit quantities (such as eigenvalues and flow properties). This clearly reveals the differential architecture underlying the various classes of generic local bifurcations, arranging them into five `$ZINGO$' branches based on whether their linear part is $Z$ero, $I$nvolutory, $N$ilpotent, $G$eneric, or $O$scillatory. 

The modern theory of bifurcations was influenced by a desire to extend to vector fields the universality achieved in the catastrophe theory of scalar potentials and the singularity theory of mappings. Those theories typically begin with a singularity {\it germ}, which represents a class of functions that are equivalent under certain transformations. From this is derived an {\it unfolding}, a parameterised family of functions that is shown to be {\it universal}, i.e.\ to capture every possible small perturbation, and hence to provide a stable {\it normal form} into which any stable system with this singularity can be transformed. Applying this process to vector fields raises not insignificant problems. 

For potentials and mappings, a number of different equivalences are used, but importantly they can all be written as explicit transformations of the function of interest (in general as $f\mapsto M\cdot\psi\circ f\circ\phi$ for some invertible matrix $M$ and diffeomorphisms $\psi,\phi$; we describe them further in \cref{sec:history}). 
To study vector fields, however, would seem to require {\it topological} equivalence, which is defined by homeomorphisms that map one field's orbits (integral curves) onto another field's. 
This is problematic because the orbits, and therefore the homeomorphisms between them, typically cannot be found in closed form. Moreover, topological equivalence cannot even distinguish between germs that are clearly distinct under perturbation (such as $x$ and $x^3$). 

This leads to an unresolved schism in bifurcation theory between its theory and its methods: while topological equivalence of orbits is used to prove universality, normal form calculations use various explicit equivalences of the field itself. 

We will show here that this can be substantially resolved by bringing the many equivalences that appear in normal form derivations under a single relation that we call {\it geometric equivalence}. This makes use of an explicit coordinate change and is therefore methodologically practical. It uses only the stable jet of the singularity --- the Taylor series taken only up to sufficient order --- and this `sufficiency' manifests as invariants that characterise each singularity class. In normal form theory the higher-order terms are then removed by topological equivalence, and while this step is still necessary for a complete theory, we omit it here because it is lengthy, has already been done elsewhere (though we will show that our results are consistent with the topological theory), and it is not of primary interest in practical applications where approximation is more the order of the day. 

The novelty is not so much in the equivalence itself, which is essentially smooth orbital equivalence up to a sufficient jet, but in its systematic application to organise the classes of local bifurcations, arranged around explicit invariants, revealing little known properties and a whole unexplored class. 
Geometric equivalence is stronger than topological equivalence (provided the $m$-jet determines the topological type, as it does for all cases here), but aims to come as close to topological equivalence as explicit transformations allow. A system can exhibit geometric degeneracies that are not topological degeneracies, as we shall see particularly for the umbilics. This reveals an important practical feature rather than a weakness of the theory, that a given topological class may have multiple normal forms under geometric equivalence, representing the realisation of that topology in systems with distinct geometries.

As this work revisits the founding ideas of bifurcation theory, it is worth highlighting some pertinent historical steps in \cref{sec:history}. 
A summary preview of the classification is given in \cref{sec:preview}, before the detailed classification is set out in \cref{sec:zingo}. 
For simplicity we give classifications only for planar vector fields, remarking on their reduction to the simpler one-dimensional case, and leaving the path to higher dimensions to \cref{sec:conc}. 
To be constructive, the proofs here are given as explicit transformations and collected in \cref{sec:trans} for convenience, along with a list of the class-defining invariants. 
We give a first look at the bifurcation geometry of the elusive vector field umbilics in \cref{sec:umbilic}. 

\Cref{sec:Kcats} briefly reviews contact equivalence and underlying catastrophes, which are then used as the basis for developing geometric unfoldings in \cref{sec:unfold}. 
In \cref{sec:conc} we give some closing remarks, including why we adopt the term `geometric' bifurcation theory in an area where geometry already plays such an intrinsic role.


\section{A short history: from Arnold's animosity to Zeeman's zeal}\label{sec:history}

Modern bifurcation theory owes much of its conceptual architecture to Ren\'e Thom's {\it catastrophes}. Thom formalised the idea that small continuous changes in a system can result in discontinuous changes in behaviour, and that these take definite local forms --- the {\it elementary catastrophes} --- determined by the number of parameters and variables required for their occurrence \cite{ps96,t75}. 
The term {\it catastrophe} is now reserved for systems governed by scalar potentials, while more general systems undergo topological changes known broadly as {\it bifurcations}. Local bifurcations occur at {\it singularities}: critical points where a local degeneracy creates a breakdown in structural stability. 

The bifurcations currently known were not derived in one great sweep, but evolved through a marathon of discovery at a time when the necessary theoretical tools were still being devised. In hindsight we can unify these foundations, bringing clear organisation to the different bifurcations, making higher codimensions accessible (going beyond a common restriction to one or two parameters), and making classifications more practically applicable. 

The concept of bifurcations itself goes back to the very inception of dynamical systems theory, long before Thom's catastrophes. 
Henri Poincar\'e had already introduced the term `bifurcation' in \cite{poincare1885}, complete with the concepts of normal forms and of structural changes induced by small perturbations. Poincar\'e himself was building on stability changes that had been noted in rotating fluid masses, e.g.\ by Jacobi \cite{jacobi1834}, which Poincar\'e crystallised into `bifurcations' as a general concept. To allow more systematic study, Aleksandr Andronov and Lev Pontryagin introduced {\it structural stability} to characterise robust or `coarse' ({\it grubye}) systems \cite{andronov1937}, helping to formalise the concept of bifurcations as occurring at the boundaries between stable domains. 

Thom's conceptual leap seems to have been in realising the universality of bifurcations, both in the mathematical forms they could take, and in the observable or `catastrophic' effect they would have on the behaviour of physical systems. He proposed that they would take certain universal geometric forms --- the elementary catastrophes --- and attempted to use them to describe the emergence of form and structure in biology through morphogenesis \cite{thom69,t75}. 

The visionary and often philosophical approach taken by Thom sparked an intellectual controversy characterised by the contrasting responses of Vladimir Arnold and Christopher Zeeman. This episode remains interesting beyond mere sensationalism: it demonstrates the real need for powerful qualitative concepts in mathematical science, in tension with the problem of basing those concepts on principles that are both rigorous and broad enough to be useful; both issues persist to this day. 

Christopher Zeeman was perhaps the most enthusiastic proponent of Thom's achievement and its applications to physics, biology, sociology and psychology, promising that it heralded a universal qualitative language for complex systems \cite{1977zeeman}. While Zeeman's zeal was perhaps excessive, it helped Thom's framework find a profound and rigorous home in fundamental physics. This was particularly demonstrated in singular optics by Michael Berry and John Nye \cite{berry77cat,berry89}, showing that optical caustics in diffraction patterns are precise physical manifestations of the catastrophe manifolds described by Thom.
The {\it umbilic} catastrophes, especially, proved essential for explaining the morphology of light reflection and refraction by fluid droplets or lenses \cite{berrynye79,nye79symbolic}. The application of catastrophe theory to physics was henceforth undeniable. 

Arnold, on the other hand, was often highly critical of Thom's theory and sceptical of its claims of universality. But he deeply appreciated Thom's insight, and worked to instil the missing rigour and to extend the limits of its universality, and in doing so laid the foundations of much of modern singularity and bifurcation theory. Notwithstanding this, certain mathematical controversies were never clearly resolved, 
for example a system that John Guckenheimer proposed in \cite{guck73} to show that while Thom's theory gave stable classes for potentials, it failed to completely describe gradient fields obtained from those potentials. 
(We will bring clarity to that objection here by placing those systems in the general class of vector field umbilics.) 

The problem here lies in attempting to turn singularity-theoretic ideas from mappings to vector fields. For mappings the idea is roughly as follows: 
The class of systems exhibiting a given singularity can be defined by equivalence to some local expression that captures its degenerate character --- the singularity {\it germ}. Every possible perturbation of this singularity is contained in a parameterised family called a versal {\it unfolding}. 
This provides a {\it normal form} that should be obtainable, via certain transformations, from any system exhibiting the singularity and its associated bifurcations. 

The transformations and equivalences used for this are all important, but depend on the context. {\it Smooth} ($\op C^\infty$) equivalence, given by a coordinate transformation ($f\mapsto (D\phi)\cdot f\circ\phi^{-1}$), is seldom used, as it rigidly preserves differential properties like eigenvalues, so that even trivially similar systems like $\dot x=x$ and $\dot x=2x$ are not smoothly equivalent. 
Catastrophes of scalar potentials are defined by {\it right} ($\op R$) equivalence ($f\mapsto f\circ\phi$), a transformation in the source space only. Singularities of smooth mappings on $\mathbb R^p\to\mathbb R^n$ are defined by right-left ($\op A$) equivalence, transforming both source and target spaces ($f\mapsto \psi\circ f\circ\phi$), or {\it contact} ($\op K$) equivalence ($f\mapsto M\cdot f\circ\phi$) if only the zero sets of the mapping are of interest. 
The theory of these is largely due to Mather \cite{mather68to71}, and a good survey is given in \cite{montaldi21}; here $\phi$ and $\psi$ are diffeomorphisms and $M$ some invertible matrix. 
Note that each of these constitutes a transformation of the function itself. However, none of these is sufficient to preserve a vector field's dynamics. 

This, instead, seems to require topological ($\op C^0$) equivalence, defined by homeomorphisms that map the orbits of one field to those of another. Unfortunately this introduces significant problems for the singularity-theoretic approach. A topological classification can no longer start from singularity germs, because topological equivalence cannot distinguish between some germs, like $f=x$ and $f'=x^p$ for any odd $p$, despite their unfoldings clearly not being topologically equivalent. Nor does topological equivalence provide a constructive tool for unfoldings, since seldom can a vector field's orbits and transformations thereof be expressed in closed form. 

So we find that no single equivalence, or combination of them, proves practical for {\it both} deriving and proving the stability of all the local normal forms found in the zoology of dynamical systems. 
In practice one finds that topological equivalence serves as an endpoint of bifurcation theory, while its normal form calculations take a multifaceted and more pragmatic approach that uses several of the equivalences and transformations above, as any standard reference reflects, e.g.\ \cite{gh02,k98}. 
Earlier works often begin with a singularity germ, which is proven to represent a unique class, using the rich variety of equivalences formalised by Mather, plus a panoply of ingenious coordinate transformations, dual/orbital conjugacies, and time rescalings. Only then is topological equivalence applied to the unfolding to prove its universality, resulting in general classifications instigated by Takens \cite{takens74sing} and Dumortier \cite{dum77,drs87,dumortier1991}. Some modern sources like \cite{k98} avoid the singularity germ altogether, assuming a parameterised family from the start, then showing it to be obtainable by smooth coordinate changes, after which topological equivalence is again applied to prove a normal form.

Following this golden age of local dynamical systems theory, interest seems to have moved away from local bifurcations. The problem seemed not to submit to such beautiful simplicity as catastrophes, and attention moved towards global and chaotic phenomena, multi-scale dynamics, and mixed-mode oscillations, see e.g.\ \cite{gh02,k98}. 
By revisiting the early steps, however, we can restore some of the catastrophe-inspired simplicity of the organising geometries. The first step in this direction was the introduction of {\it underlying catastrophes} of vector fields in \cite{j22cat}, which are essentially catastrophes of the zeros of a vector field with no concern for the surrounding flow dynamics, and are easily detectable using a family of explicitly calculable `$\op B$' determinants; we will show the role these play in the classification below, and recount their definitions in \cref{sec:Kcats}.


\section{The classification -- a preview}\label{sec:preview}

\noindent
In what follows we will arrange the bifurcation classes into five distinct branches given in \cref{fig:zingo}.

\begin{table}[h!]\footnotesize
\centering\setlength{\tabcolsep}{4pt}
\begin{tabular}{|c|c|l|l|l|}\hline
	 	&	class	& 
				common name	& germ	& unfolding	\\
			\hline\hline
	 $I$&$I_+$	&
			star node		& $\pm(x,y,z,...)$	& 	\\
	 &$I_-$	&
			$1\!:\!1$ saddle		& $(y,x,z,...)$	& 	\\
	$G$& $G_0$	& 
			generic equilibrium	& $(y,\pm y-\delta x,z,...)$		& 	\\\hline\hline
	$G$	& 		& 
		\it	Generic cuspoids	& 		& 	\\\hline
		& $G_1$	& 
			fold		& $(y+x^2,\pm y,z,...)$		& $+(\mu_1,0,...)$	\\
		& $G_2$	& 
			cusp		& $(y\pm' x^3,\pm y,z,...)$		& $+(\mu_1+\mu_{2}x,0,...)$	\\
		& $G_r$	& 
				:	& $(y+x^{r+1},\pm y,z,...)$	& $+(\mu_1+...+\mu_{r}x^{r-1},0,...)$	\\\hline\hline
	$O$	& 		& 
		\it	Oscillations	& 	& 	\\\hline
		& $O_1$	& 
			Hopf	& $(y+l_1 x^3,- x,z,...)$	& $+(\mu_1x,0,...)$	\\
		& $O_2$	&
			Bautin	& $(y+l_2 x^5,- x,z,...)$ 	& $+(\mu_1x+\mu_2 x^3,0,...)$	\\
		& $O_r$	&generalised Hopf	& $(y+l_r x^{2r+1},- x,z,...)$	& $+(\mu_1x+...+\mu_r x^{2r-1},0,...)$	\\\hline\hline
	$N$	& 	& 
		\it	Nilpotents 	& 	& 	\\\hline
		& $N_{1,2}$	& 
			nilpotent fold  	& $(y,\;x^2\pm xy,z,...)$	& $+(0,\mu_1+\nu_1 y,0,...)$	\\
			&&\;\scriptsize\it(Bogdanov-Takens)&&\\
		& $N_{1,3}$	& 
			nilpotent fold	\scriptsize(cod 3)& $(y,\;x^2\pm x^3y,z,...)$	& $+(0,\mu_1+(\nu_1+\nu_2x)y,0,...)$	\\
		& $N_{2,3}$	& 
			nilpotent cusp & $(y,\;\pm x^3\pm x^2y+n_1xy,z,...)$	& $+(0,\mu_1+\nu_1x+\nu_2y,0,...)$	\\
		& $N_{a,r}$ 	&
			nilpotent cuspoids& 	
					$\displaystyle(y,\;\sum_{i=a}^{s}m_ix^{i+1} +  \sum_{j=b}^{s} n_j x^jy,z,...)$	&
					$\displaystyle+(0,\sum_{i=1}^{a}\mu_{i}x^{i-1}+\sum_{j=1}^{b}\nu_{j}x^{j-1}y$
					\\	
			&&\qquad\;\;\;\;\scriptsize(cod\;\;$r\le 2s$)$^\dagger$	
						& 
						\qquad\qquad\qquad\qquad\;\;\;\;\scriptsize$s=\max(a,b)$
											 &	\\\hline\hline
	$Z$	& 	& 
		\it	Umbilics	& 	& 	\\\hline
		& $Z_4$	& 
			hyperbolic/elliptic 	& $(xy+\hf y^2,\hf L_1 x^2+\hf L_2 y^2,z,...)$	& $+(\mu_1,\mu_2+\mu_3 x+\mu_4 y,...)$	\\
			&&&\scriptsize\quad with\;\;$[(L_1+4L_2)L_1\neq0]$&\\
		& $Z_5$	& 
			parabolic 	& $(xy+\hf y^2,\hf L_1 x^2+\hf L_2 y^2+\sfrac13x^3,...)$	& $+(\mu_1,\mu_2+\mu_3 x+\mu_4 y+\hf\mu_5x^2,...)$	\\
			&&&\scriptsize\quad with\;\;$[(L_1+4L_2)L_1=0\neq L_2]$&\\
		& $Z_r$	& 
			symbolic, ...$^\star$	& &\\
			\hline
\end{tabular}
\smallskip
\caption{\small\sf Summary of bifurcation classes arranged into branches, with common names, germs and unfoldings. 
For key references see: $G_0,I_\pm$ \cite{dum77,t75}, Hopf \cite{andronov73,hopf42,mars76}, Bautin \cite{bautin76,mars76}, nilpotents \cite{bogdanov81,bog75,dumortier1993,drs87,dumortier1991,takens74sing}.
(Compare this table for example with Table 1 in \cite{a93v} whose entries correspond to branch $G$ and classes $O_1$, $N_{1,2}$.)\\
$\dagger$ The $N_{a,r}$ formulae are schematic, some unfolding parameters $\mu_i,\nu_j$ may be removable case by case. \\
$\star$ Higher orders $Z_{r>5}$ of the umbilics remain to be studied.}\label{fig:zingo}
\end{table}

\begin{figure}[h!]\centering
	\includegraphics[width=0.85\textwidth]{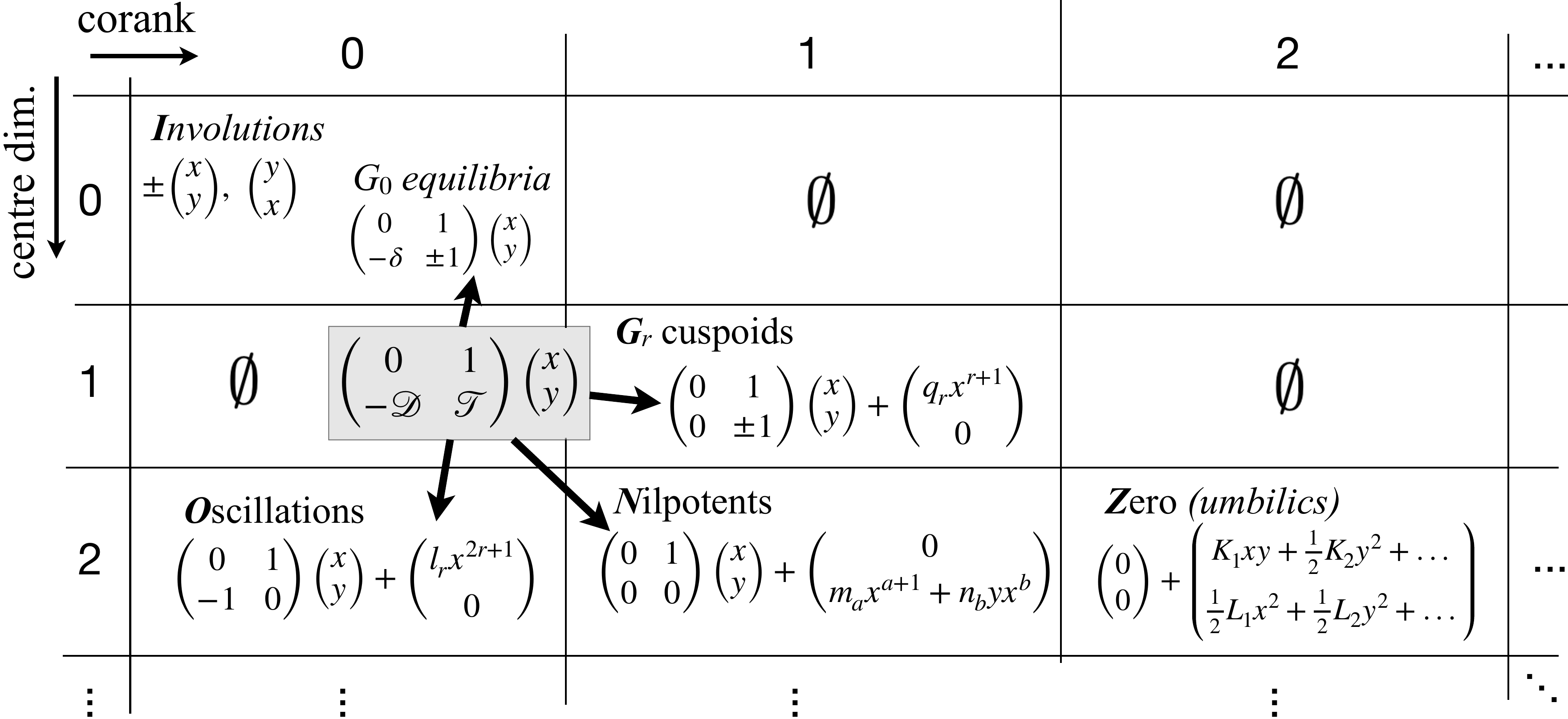}\vspace{-0.2cm}
	\caption{\small\sf Local bifurcations arranged by corank and centre dimension, showing the germ of each of the branches labelled $Z,I,N,G,O$. ($\emptyset$ denotes an empty field.) 
	}\label{fig:zingotable}
\end{figure}

Further insight is given by arranging these by corank (dimension of the null space of their Jacobian) and centre dimension (number of eigenvalues of the Jacobian with vanishing real part), as in \cref{fig:zingotable}. 

\newpage
\section{Geometric equivalence and the $ZINGO$ bifurcation tree}\label{sec:zingo}

To establish equivalence classes of vector fields, we will first need to be able to compare two fields $f(\ve x)$ and $g(\ve x)$ up to a certain jet. We assume both are smooth on some neighbourhood of $\ve x=0$.

\begin{definition}\label{def:mjet}
	Two vector field germs $f$ and $g$ are $m$-jet equivalent at a point $\ve x_0 \in \R^n$ if $f(\ve x_0)-g(\ve x_0)=0$, and all the partial derivatives of $f-g$ at $\ve x_0$ vanish up to and including the $m$-th order.
%
\end{definition}

Our interest below will be in whether two fields are $m$-jet equivalent up to some transformation. 
We will assume smooth vector fields for simplicity, but the extension to $r$-times differentiable fields is obvious. 

	Let $f: (\R^n,\ve u_0) \to \R^n$ be a vector field germ. Let $M$ be a pair $(\Phi,\psi)$ consisting of a smooth diffeomorphism germ $\Phi: (\R^n,\ve u_0) \to (\R^n,\ve x_0)$ and a smooth function germ $\psi: (\R^n,\ve u_0) \to (\R,\psi_0)$, representing a coordinate change $\ve x=\Phi(\ve u)$ and a strictly positive time rescaling $\psi(\ve u)$, 
	which transforms $f$ into a field $\tilde f$ according to 
	$\tilde f\bb{\Phi(\ve u)}=\psi(\ve u)\,D\Phi(\ve u)\,f(\ve u)$, that is, 
	\begin{align}\label{trans}
		\tilde f=Mf:=\bb{\psi\cdot D\Phi\cdot f}\circ\Phi^{-1}\;.
	\end{align}


\begin{definition}\label{def:geome}
	Two vector field germs $f : (\R^n,\ve u_0) \to \R^n$ and $g : (\R^n,\ve x_0) \to \R^n$ are said to be geometrically equivalent (more precisely $m$-jet geometrically equivalent) if there exists some transformation $M$ for which $g$ is $m$-jet equivalent to $\tilde f=Mf$ as given by \cref{trans}. 
\end{definition}

This defines an equivalence relation because composing two transformations of the form \cref{trans}, or inverting one, gives another of the same form (the time rescalings multiply, so remain positive), so the pairs $M$ form a group acting on vector field germs. Moreover, because $f(\ve u_0)=0$, the $m$-jet of $Mf$ is determined solely by the $m$-jets of $f$, $\Phi$, and $\psi$, (in fact for $\psi$ the $(m-1)$-jet suffices), so terms of higher order in any of them cannot affect it. The group properties therefore survive the truncation to $m$-jets in \cref{def:geome}; for instance, if $g$ is $m$-jet equivalent to $M_1f$, and $h$ is $m$-jet equivalent to $M_2g$, for some pairs $M_i=(\Phi_i,\psi_i)$, then $h$ is $m$-jet equivalent to $M_2(M_1f)$. 

Below we will develop a classification of bifurcations of planar vector fields based on these definitions. 
%
For each class we find a set of invariants of the transformation $M$, that is, quantities that are equal for the vector field $f$ and its transformations $Mf$, $M^2f$, etc. 
Note that they are invariants with respect to the specific $M$ given, associated with the group's identity operation, but their behaviour for arbitrary $M$ is summarised in \cref{sec:inv}. 
These generalise quantities like the determinant and trace of the Jacobian at an equilibrium, and the Lyapunov coefficient of a Hopf bifurcation. 
We also use the opportunity to summarise some less well-known results on each class.

We give a leading-order jet of $\tilde f$ for each class, showing that they correspond to known normal forms, and we give the explicit transformations used to obtain them. 
While the proofs of some of these normal forms exist elsewhere
, the transformations given in standard texts often consist of multiple lengthy and explicit steps, even in one dimension. 
In practice this can make it difficult to identify or locate bifurcations in complex models, or to transform a model into a normal form for further study, even numerically. We show here how these can be written explicitly and with relative simplicity using the single transformation \cref{trans}, and we give the explicit set of transformations in \cref{sec:trans}.

For each case we will give the unfolding under the geometric equivalence in \cref{sec:unfold}. The normal form unfoldings agree with the standard literature, and are well known for all cases except the umbilic, which we will therefore analyse in some detail.

\medskip

We will deal with the germ $f$ of a vector field at $\ve x=0$, satisfying $f(0)=0$. 
As we deal only with jets in forming the relation \cref{trans}, it will be useful to write the formal Taylor expansion of $f$ at $0 \in \R^2$, in coordinates $\ve x=(x,y)$, as 
\begin{align}\label{fseries}
	f(x,y) = 
	\bb{\begin{array}{l}
		a_{10} x + a_{01} y + \hf{a_{20}} x^2 + a_{11} xy + \hf{a_{02}} y^2 + \cdots \\ 
		b_{10} x + b_{01} y + \hf{b_{20}} x^2 + b_{11} xy + \hf{b_{02}} y^2 + \cdots
	\end{array} }.
\end{align}
with coefficients {\footnotesize$\bb{\begin{array}{c}\!\! a_{ij} \!\!\\\!\! b_{ij} \!\!\end{array}}$}$=\sfrac{\partial^{i+j} f(0,0)}{\partial x^i\partial y^j}$. 
Similarly for the change of variables $\Phi$ and time rescaling $\psi$, assuming $\Phi(0,0)=0$ and $\psi(0,0)>0$, we write
\begin{subequations}\label{mapseries}
\begin{align}
	\Phi(x,y)&=\bb{\begin{array}{l}
		c_{10} x + c_{01} y + \hf{c_{20}} x^2 + c_{11} xy + \hf{c_{02}} y^2 + \cdots \\ 
		d_{10} x + d_{01} y + \hf{d_{20}} x^2 + d_{11} xy + \hf{d_{02}} y^2 + \cdots
	\end{array} }\;,\\
	\psi(x,y) &= \psi_{00} + \psi_{10} x + \psi_{01} y + \hf{\psi_{20}} x^2 + \psi_{11} xy + \hf{\psi_{02}} y^2 + \cdots\;.
\end{align}
\end{subequations}
We require $\Phi$ to be a local diffeomorphism and $\psi$ to be positive near $0$, which hold if
\begin{align}\label{mapnonsingular}
c_{10} d_{01} - c_{01} d_{10} \neq 0\;,\qquad \psi_{00}>0\;.
\end{align}

\subsection{The 1-jet and the 5 ZINGO branches}

\begin{proposition} \label{thm:1jets}
	Let $\germ f$ be a planar vector field germ such that $f(0,0)=0$. 
	Then $\germ f$ is $1$-jet geometrically equivalent either to: 
	$\tilde f(x,y)=0$, or $\tilde f(x,y)=\pm${\footnotesize$\bb{\begin{array}{c}\!\!x\!\!\\\!\!y\!\!\end{array}}$}, or
	\begin{equation}\label{Gjet}
		\tilde f(x,y) = \bb{\begin{array}{cc}
			0 &1 \\
			-{\op D}  & {\op T} 
		\end{array}} \, \bb{\begin{array}{c}
			x \\ y
		\end{array}}\; 
	\end{equation}
	where $\op T= \tr(Df(0,0))$ and $\op D=\det (Df(0,0))$. 
\end{proposition}

\noindent Rather than proving this result directly, we split it into five branches and prove each of them in \crefs{sec:I}{sec:Z}. 

\begin{corollary}
	Any planar vector field $f$ for which $f(0,0)=0$ is $1$-jet geometrically equivalent to 
	\begin{align}
		\tilde f(x,y) = A \bb{\begin{array}{c}x \\ y\end{array}}\;,
	\end{align}
	and belongs to one of five geometric `branches', where $A$ is one of the following $2 \times 2$ matrices:
	\begin{itemize}
		\item $Z$-branch: 
			$A=\bb{\begin{array}{cc}0 & 0 \\0 & 0\end{array}}$   ({\it umbilics: vanishing Jacobian $Df(0,0)=0$});
		\item \;$I$-branch: 
			$A=\pm\bb{\begin{array}{cc}1& 0 \\0 & 1\end{array}}
			\;\;{\rm or}\;\;
				\bb{\begin{array}{cc}0 & 1 \\1& 0\end{array}}
				$\;  
				({\it involutions: $[Df(0,0)]^2=\alpha^2\id,\;\alpha\neq0$});
		\item $N$-branch: 
			$A=\bb{\begin{array}{cc}0 & 1 \\0 & 0\end{array}}$  ({\it nilpotent: vanishing determinant and trace $\op D=\op T=0$});
		\item $G$-branch: 
			$A=\bb{\begin{array}{cc}0 & 1 \\-\delta& \pm1\end{array}}$ ({\it generic: $\delta=\op D/|\op T|^2$, including cuspoids $\op D=0$});
		\item $O$-branch: 
			$A=\bb{\begin{array}{cc}0 & 1 \\-1 & 0\end{array}}$  ({\it oscillations: $\op D>0=\op T$});
	\end{itemize}
	where again $\op T= \tr(Df(0,0))$ and $\op D=\det (Df(0,0))$, and $\id$ denotes the $2\times2$ identity matrix.
\end{corollary}

The names here reflect the character of the Jacobian, distinguishing:
the $Z$ branch with {\it zero} Jacobian (or with corank-2 Jacobian in higher dimensions), 
the $I$ branch whose Jacobian is an {\it involution} (up to time rescaling), 
the $N$ branch whose Jacobian is {\it nilpotent}, 
the $G$ branch whose Jacobian is in a sense the most {\it generic}, 
the $O$ branch whose traceless Jacobian with positive determinant creates {\it oscillations}. 
These apply to $\R^2$, while in $\R$ the only branch is $G$, and $\R^{n\ge3}$ consists of these five, plus additional branches formed from combinations of these, and as yet unexplored cases of corank 3 and above.

In the sections below we shall see how each branch separates out distinct hierarchies of bifurcation classes, and we extend the 1-jet `roots' above to obtain their normal forms. 
The fact that these constitute topologically stable normal forms has been proven elsewhere for most cases in the `$INGO$' branches. We use the opportunity to bring together some less well-known but notable results from the rich literature, before taking a closer look at the little-known $Z$ branch. 

An important comparison for the classification here is the `W' classification in \cite[Section VI]{dum77} 
where normal forms were obtained by a variety of methods. Our approach, built around the explicit geometric equivalence of \cref{def:geome}, reorganises these a little, simplifies the analysis and the normal forms in some cases, and provides some new insights into each of the bifurcations that result. 

\subsection{Branch $I$ and class $G_0$ (hyperbolic equilibria)}\label{sec:I}


If the trace of the Jacobian is non-vanishing, $\tr Df(0,0)\neq0$, then we have a case falling under one of the following two propositions. 

\begin{proposition}\label{thm:invG0}
	The condition that $\tr Df(0,0)\neq0$ and $[Df(0,0)]^2\neq\alpha^2\id$ for any $\alpha\neq0$ is invariant under transformations of the form \cref{trans}. If this holds then we say $\germ f \in G$, and 
	any germ $\germ f\in G$ is $1$-jet geometrically equivalent to 
	\begin{align}\label{G0jet}
		\tilde f(x,y) = \bb{\begin{array}{cc}0&1\\-\delta&\pm1
		\end{array} }\bb{\begin{array}{c}x\\y\end{array}}\;
	\end{align}
	for some $\delta\in\mathbb R$. 
	If $\det Df(0,0)\neq0$ then $\delta\neq0$, and we say $\germ f \in G_0$, with the condition $\det Df(0,0)\neq0$ also invariant under transformations of the form \cref{trans}. 
\end{proposition}
\begin{proof}
The invariance properties in \cref{thm:invG0} follow from the invariance of the eigenvalues of $Df(0,0)$ under linear coordinate transformations. The transformation $\tilde f=Mf$ given by \cref{trans} to obtain the 1-jet \cref{G0jet} is given by \cref{G0trans} in \cref{sec:G0Itransform}. 
\end{proof}

Thus we have a branch $G$, made up of generic hyperbolic equilibria in the class $G_0$, and its complement $G_{r\ge1}=G\setminus G_0$, which we leave to the next section. 

There are two types of hyperbolic equilibrium in the plane that cannot be transformed into \cref{G0jet}, known as the `star node' and the `1:1 resonant saddle', which we refer to as classes $I_+$ and $I_-$. Both belong to the branch $I=I_+\cup I_-$, in which the Jacobian $Df(0,0)$ is an involution up to a time rescaling. 

\begin{proposition}\label{thm:invI}
	The condition $[Df(0,0)]^2=\alpha^2\id$ for some $\alpha\neq0$ is invariant under transformations of the form \cref{trans}, and if it holds then we say $\germ f\in I$. If $\tr Df(0,0)\neq0$ we say $\germ f \in I_+$, and if $\tr Df(0,0)=0$ we say $\germ f \in I_-$; 
	any germ $\germ f\in I$ is $1$-jet geometrically equivalent to 
	\begin{align}\label{Ijet}
		\tilde f(x,y) = \pm\bb{\begin{array}{c}x\\y\end{array}}\;\;{\rm in}\;\;I_+\;\;\;\;{\rm or}\;\;\;\;
		\tilde f(x,y) = \bb{\begin{array}{c}y\\x\end{array}}\;\;{\rm in}\;\;I_-\;.
	\end{align}
\end{proposition}

\begin{proof}
The invariance property in \cref{thm:invI} follows from the fact that, if the linear map $Df(0,0)$ is an involution up to time rescaling, then it remains so under linear coordinate transformations, and hence under transformations of the form \cref{trans} up to the 1-jet. 
If $\tr Df(0,0)\neq0$ and $Df(0,0)=\alpha\id$ for some $\alpha\neq0$, then $f$ is immediately equal to the 1-jet \cref{Ijet} in $I_+$ up to a positive time rescaling $\psi_{00}=1/|\alpha|$. If $\tr Df(0,0)=0$ and $[Df(0,0)]^2=\alpha^2\id$ for some $\alpha\neq0$, then $f$ is mapped into the 1-jet \cref{Ijet} in $I_-$ by the transformation given by \cref{Itrans} in \cref{sec:G0Itransform}.
\end{proof}

The fact that the 1-jets of $G_0$ and $I_\pm$ in \cref{G0jet}-\cref{Ijet} constitute topological normal forms simply follows from the Hartman-Grobman theorem \cite{hartman64}. 
They describe hyperbolic equilibria, not bifurcations, but appear as separate classes because only `typical' cases can be mapped onto $G_0$ by \cref{trans}, while $I_\pm$ represent classes that are isolated up to smooth transformations. This geometry also has global implications, for example in homoclinic connections to a $1:1$ saddle, but these are beyond our scope here. 

\subsection{$G$ branch (cuspoids)}\label{sec:G}


That part of $G$ that excludes the generic equilibria in $G_0$ consists of the {\it cuspoid} bifurcations: the fold, cusp, swallowtail, etc.

\begin{proposition}\label{thm:Gclass}
	The condition $\det Df(0,0)=0\neq\tr Df(0,0)$ is invariant under transformations of the form \cref{trans}; if it holds then we say $\germ f \in G_r$ for some $r>0$. 
	Any germ $\germ f\in G_{r>0}$ is 
	2-jet geometrically equivalent to
	\begin{align}\label{G1}
		\tilde f(x,y) = \bb{\begin{array}{c}
			y +  q_1x^2 \\ \pm y 
		\end{array}}
	\end{align}
	for some $q_1\in\R$. 
\end{proposition}
\begin{proof}
Again the invariance property here, as it concerns only the Jacobian, follows from the invariance of eigenvalues under linear coordinate transformations. The transformation $Mf$ defined in \cref{trans} to obtain the 2-jet \cref{G1} from a general vector field $f$ is given by \cref{Gtrans1} in \cref{sec:Gtransform}. 
\end{proof}

In calculating the transformation $M$ we find a formula for the quantity $q_1$, given by 
\begin{align}\label{Gq1}
	q_1&
		=  -\hf a_{01}^3\op T\;Q(-\chi,\eta)
		\\	{\rm where}\quad
	&Q(u,v)=(a_{20}u+ b_{20})-(\eta+v)(a_{11}u+ b_{11})-\sfrac{\eta^2\chi}{u}(a_{02}u+ b_{02})\;,\nonumber\\
	{\rm and}\qquad
	 &\chi=\sfrac{b_{01}}{a_{01}}
	 \;,\qquad 
	 \eta=\sfrac{a_{10}}{a_{01}}
	 \;,\qquad \op T=a_{10}+b_{01}\;,\nonumber
\end{align} 
assuming $a_{01}\neq0$ (otherwise if $a_{01}=0\neq b_{10}$ we just swap $a_{ij}\leftrightarrow b_{ji}$, if $b_{01}=0\neq a_{10}$ then $q_1=b_{02}/2|a_{10}|$, and if $a_{01}=b_{10}=0$ then $q_1=a_{20}/2|b_{01}|$), 
 in terms of the coefficients $a_{ij},b_{ij},$ of the general series expansion \cref{fseries}. 
(Note the term $\sfrac{\eta^2\chi}{u}$ has no genuine singularity: $Q$ will only be evaluated at $u=\eta$ where the term equals $\eta\chi$, or at $u=-\chi$ where the term equals $-\eta^2$, as expanding in terms of the $a_{ij},b_{ij},$ confirms).

This expression for $q_1$ is invariant under the mapping $\tilde f=Mf$ as given in \cref{sec:Gtransform}, by which we mean that successive applications of the mapping $M$ to give $f\mapsto Mf\mapsto M^2f\mapsto ...$ achieve the same form \cref{G1} with the same coefficient $q_1$. 
The quantity $q_1$ characterises the quadratic contact between the zero sets of the two components of $f$ (or $\tilde f$). 
It is also related to the $\op B$ functions characterising underlying catastrophes (from \cite{j22cat} and summarised in \cref{sec:Kcats}) by
\begin{align}\label{q1andB}
	q_1= \frac{a_{01}^2\op T}{2b_{01}}\op B_{2,1}=-\hf a_{01}\op T\;\op B_{2,2}\;.	
\end{align}

If $q_1\neq0$ then \cref{thm:Gclass} defines the class $G_1$, and then a simple rescaling $(x,y)\mapsto(q_1^{-1}x,q_1^{-1}y)$ scales out $q_1\mapsto1$ in \cref{G1}. 

If $q_1=0$ then we can extend this to say that a germ $\germ f\in G_r$ is $(r+1)$-jet geometrically equivalent to
	\begin{align}\label{Gr}
		\tilde f(x,y) = \bb{\begin{array}{c}
			y + q_rx^{r+1} \\ \pm y 
		\end{array}}
	\end{align}
	for some $r=1,2,3,...$, where $q_r=\pm1$, with $q_i=0$ for $i=1,...,r-1$. This is consistent with standard results on one-dimensional systems, see e.g.\ \cite{a93v,soto73}, the latter of which proves that these define topological classes. 
	We expect the quantities $q_r$ to be invariants, like $q_1$, under the appropriate map $Mf$ expanded to its $(r+1)$-jet, with general expressions that should be obtainable in terms of the underlying catastrophe functions $\op B_{r+1,i_1...i_r}$ (see \cref{sec:Kcats}), but finding these transformations $M$ and invariants $q_r$ in the general case $r\ge2$ is left to future work.

	For $r=1$ the system \cref{Gr} is of course the well-known saddle-node bifurcation, for $r=2$ it is the cusp, for $r=3$ the swallowtail, and so on. 
	If $r$ is odd then the singularity perturbs into $\hf(j+1)$ nodes and saddles with $j=1,3,5,...,r$. 
	If $r$ is even then the sign of $q_r$ determines the topological type of the singularity, namely: 
	if $\sign(q_r)=\tr(D\tilde f(0,0))$ (i.e.\ equal to the sign on the second row of \cref{Gr}), the singularity is of nodal type and under perturbation creates $\hf j+1$ nodes and $\hf j$ saddles; 
	if $\sign(q_r)=-\tr(D\tilde f(0,0))$ (opposing the sign on the second row of \cref{Gr}), the singularity is of saddle type and under perturbation creates $\hf j+1$ saddles and $\hf j$ nodes; in both cases with $j=0,2,4,...,r$.

An unfolding of \cref{Gr} is known to be given by
	\begin{align}\label{Gunfold}
		F(x,y,\mu_1,...,\mu_r) = \bb{\begin{array}{c}
			y + q_rx^{r+1} +\mu_rx^{r-1}+...+\mu_1 \\ \pm y 
		\end{array}}\;
	\end{align}
for which we will show a derivation in \cref{sec:Gunfold} (see also e.g.\ \cite{a93v,ps96}).

\subsection{$O$ branch (oscillations)}\label{sec:O}

\newcommand{\bino}[2]{\mbox{\tiny$\bb{\begin{array}{c}\!\!\!\!#1\!\!\!\!\\\!\!\!\!#2\!\!\!\!\end{array}}$}}

The branch $O$ consists of the extensively studied Hopf bifurcation and its higher-order generalisations (the Bautin bifurcation and so on). We bring together here some less well-known but noteworthy results, as well as providing an explicit geometric formula for the Lyapunov coefficient and an alternative normal form. 

\begin{proposition}\label{thm:O}
	The condition that $\tr Df(0,0)=0$ and $\det Df(0,0)>0$ is invariant under transformations of the form \cref{trans}; if it holds then we say $\germ f \in O$. 
	Any germ $\germ f\in O$ is 3-jet geometrically equivalent to
		\begin{align}\label{O3}
		\tilde f(x,y) = \bb{\begin{array}{c}
			y + l_1x^3 \\
			- x
		\end{array}}\;,
	\end{align}
	where $l_1\in\R$ is the $1^{st}$ Lyapunov coefficient. 
\end{proposition}
\begin{proof}
The invariance of the vanishing trace and positive determinant is trivially true under any diffeomorphism (which $M$ in \cref{trans} is at least up to the 3-jet). The transformation $\tilde f=Mf$ to obtain \cref{O3} from a general $f$ is given by \cref{Otrans1}-\cref{Otrans3} in \cref{sec:Otransform}. 
\end{proof}

In finding the transformation $M$ we find a particular expression for $l_1$ that is an invariant of $M$, which we will return to below.

First, if $l_1\neq0$ then we say $\germ f\in O_1$, and we can extend \cref{thm:O} to say that any germ $\germ f\in O_r$ is $(2r+1)$-jet geometrically equivalent 
	to
	\begin{align}\label{Or}
		\tilde f(x,y) = \bb{\begin{array}{c} y+l_rx^{2r+1}  \\ - x \end{array}} 
	\end{align}
	where $l_r\in\R$ is the $r^{th}$ Lyapunov coefficient, and $l_i=0$ for $i=1,...,r-1$, $r\in\cc{1,2,3,...}$. 
In the standard literature the normal forms of these classes are usually given in radially symmetric form or in complex variables, generally expressible as
	\begin{align}\label{OrH}
		\hspace{1.2cm}
		\tilde f_H(u,v) = \bb{\begin{array}{c} v+L_ru(u^2+v^2)^{r}  \\ - u+L_rv(u^2+v^2)^{r} \end{array}}\;
	\end{align}
	for $r\ge1$, including the so-called Hopf normal form for $r=1$ and Bautin normal form for $r=2$. 
	The general expression \cref{OrH} for the $(2r+1)$-jet is derived by smooth equivalence and proven to give a topological normal form in \cite{t73} (it is also inferred from the odd-symmetry properties of the radial equation by $\op K$-equivalence in \cite{gs84}), while a proof and derivation for $r=1$ can be found in \cite{k98}.

The Lyapunov coefficients $l_r$ and $L_r$ that appear in \cref{Or} and \cref{OrH} are equivalent up to a strictly positive factor, 
\begin{align}
	l_r
	=\frac{(2r+2)!!}{(2r+1)!!}L_r\;.
\end{align}
%
Our form \cref{Or} is related to \cref{OrH}, up to terms of order $2r+1$, by a coordinate transformation
\begin{align}
	&x=u+vL_r P\;,\qquad  P=\bar a_1u^{2r}+...+\bar a_{2i+1}u^{2(r-i)}v^{2i}+...+\bar a_{2r+1}v^{2r}\;,\nonumber\\
	&y=v+uL_r Q\;,\qquad  Q=\bar b_0u^{2r}+...+\bar b_{2i}u^{2(r-i)}v^{2i}+...+\bar b_{2r}v^{2r}\;,
\end{align}
where the coefficients of the polynomials $P$ and $Q$ are given by recurrence relations
\begin{align}
	\bar b_{2i}&=\sfrac1{2i}(\bino{r}{i-1}+(2r-2i+2)\bar b_{2i-2}+\bar a_{2i-1})\;,	\quad \bar b_0=1-l_r/L_r\;,	\nonumber\\
	\bar a_{2i+1}&=\sfrac1{2i+1}(\bino{r}{ i}+(2r-2i+1)\bar a_{2i-1}-\bar b_{2i})\;,  \quad\;\;\;\; \bar a_1=0\;,	
\end{align}
for $i=1,...,r$. Effectively this obtains \cref{OrH} as a radial averaging of \cref{Or}. 

\bigskip

	Formulae for the $r^{th}$ Lyapunov coefficient $l_r$ (or $L_r$) are known for $r=1,2$; see \cite{k98}. In deriving \cref{O3} using the geometric equivalence \cref{trans} we find an explicit formula for $l_1$, equivalent to one found previously in \cite{andronov73} but not widely known, namely	
	\begin{align}\label{lyapab}
		l_1
		&= \frac1{6a_{01}\sqrt\delta}\Big(Q_3 -\frac{1}{\delta}Q_2\Big)\;,\\
		{\rm with}\qquad
		Q_3
			&=a_{01}(a_{30}+b_{21})-b_{10}(a_{12}+b_{03})+2b_{01}(a_{21}+b_{12})\;,\nonumber\\ 
		Q_2&=
		\bb{a_{11}+b_{02}} \cc{ \beta\cdot B\cdot A  +  b_{01}{(a_{20},a_{11})\times\beta} } \nonumber\\&\;\;\; 
    		+ \bb{a_{20}+b_{11}} \cc{ \alpha\cdot B\cdot A  + a_{10}{(b_{11},b_{02})\times\alpha}  } \;, \nonumber
	\end{align}
	where $\delta=a_{10}b_{01}-a_{01}b_{10}$ and 
	\begin{align}
		\alpha&=(a_{10},a_{01})\;,\qquad \beta=(b_{10},b_{01})\;,		\nonumber\\
		B&=\bb{\begin{array}{ccc}a_{20}&a_{11}&a_{02}\\b_{20}&b_{11}&b_{02}\end{array}}\;,\quad
		A=\bb{\begin{array}{c}-a_{01}\\a_{10}\\b_{10}\end{array}}  \;,
	\end{align}
	with $a_{ij},b_{ij},$ being the coefficients of a general vector field $f$ as given in \cref{fseries}. 
	Note that this requires $a_{01}\neq0$, which {\it must} hold, since $\tr Df(0,0)=a_{10}+b_{01}=0$ and $\det Df(0,0)=a_{10}b_{01}-a_{01}b_{10}>0$ together give $a_{01}b_{10}<-a_{10}^2\le0$.

It is a straightforward exercise to show that the formula \cref{lyapab} is equal to standard formulae for the first Lyapunov coefficient, for instance in \cite{k98,mars76}, but \cref{lyapab} is explicit, whereas standard forms require the calculation of eigenvalues and eigenvectors. An explicit form previously appeared in \cite{verduzco}, but requires the system first to be put into Jordan normal form. 

	This expression for $l_1$ has the important property that it is an invariant of the transformation $M$ as given in \cref{sec:Otransform}, that is, the fields $f$, $Mf$, $M^2f$, etc.\ have the same form \cref{O3} with the same coefficient $l_1$.

A benefit of the expression \cref{lyapab} is the geometric insight it gives to the Lyapunov coefficient. 
The term $Q_2$ is factorised in terms of the quantities $\partial_x\nabla\cdot f=a_{20}+b_{11}$ and $\partial_y\nabla\cdot f=a_{11}+b_{02}$, which characterise the divergence of the quadratic terms 
		$\hf(\sfrac{\partial\;}{\partial x},\sfrac{\partial\;}{\partial y})\cdot f^{(2)}(x,y)=(x\partial_x+y\partial_y)\nabla\cdot f$, 
and the matrix $B$ containing the second derivatives of the vector field. 
If we write $f(x,y)=f^{(1)}(x,y)+\hf f^{(2)}(x,y)+\sfrac1{3!}f^{(3)}(x,y)+...$ where $f^{(r)}(x,y)=\sum_{i=0}^r\binom{r}{i}\sfrac{\partial^r f(0,0)}{\partial x^i\partial y^{r-i}}x^iy^{r-i}$, then $Q_3$ contains the cubic coefficients $a_{ij},b_{ij},$ with $i+j=3$, and makes up the entire expression \cref{lyapab} if the quadratic terms vanish (for instance in the normal form \cref{O3} or in the Hopf normal form). We give an even more geometrically insightful form at the end of \cref{sec:Otransform} by rewriting this in terms of derivatives of a general vector field rather than the coefficients of the series expansion \cref{fseries}.


An unfolding of \cref{Or} is 
	\begin{align}\label{Ounfold}
		F(x,y,\mu_1,...,\mu_r) = \bb{\begin{array}{c} y + x(l_rx^{2r}+\mu_rx^{2r-2} + ... + \mu_1) \\ - x \end{array}} \;,
	\end{align}
as can be inferred from the normal form in \cite{t73}, or derived by the unfolding process we show for $r=1$ in \cref{sec:Ounfold}.

\subsection{$N$ branch (nilpotents)}\label{sec:N}

The nilpotents are an interesting branch that can appear somewhat obscure in the way they enter traditional bifurcation theory. From the viewpoint of contact ($\op K$) equivalence they are indistinguishable from the $G$ cuspoids: they consist of equilibria colliding in folds, cusps, swallowtails, etc. Their {\it nilpotence}, however, arising because not only $\det Df(0,0)=0$ but also $\tr Df(0,0)=0$, has topological implications for the vector field $f$ that involve local connections between stable and unstable manifolds and limit cycles. 

Despite the complications this creates, the nilpotents have been studied extensively in \cite{bogdanov81,bog75,drs87,dumortier1991,takens74sing}. We give only a few results that show how they lie within our framework, and recommend these references for a more in-depth treatment, as there is much to these `double zero eigenvalue' systems beyond the well-known Bogdanov-Takens bifurcation.

\begin{proposition}\label{thm:N}
	The condition $\det Df(0,0)=\tr Df(0,0)=0$ but $Df(0,0)\neq0$ is invariant under transformations of the form \cref{trans}; if it holds then we say $\germ f \in N$. 
	Any germ $\germ f\in N$ is 2-jet geometrically equivalent to 
	\begin{align}\label{Nr2}
		\tilde f(x,y) = \bb{\begin{array}{c}
			y \\ m_1 x^2 +  n_1 xy
		\end{array} }\;, 
	\end{align}
	for some $m_1,n_1\in \R$. 
\end{proposition}
\begin{proof}
As before the invariance property follows from the invariance of eigenvalues under linear coordinate transformations. The transformation $Mf$ defined in \cref{trans} to obtain the 2-jet \cref{Nr2} from a general vector field $f$ is given by \cref{N1trans} in \cref{sec:Ntransform}. 
\end{proof}

This was first derived in \cite{arnold72,bog75}, and an alternative form was given in \cite{takens74sing}, as summarised in \cite{gh02}, including the proof that \cref{Nr2} constitutes a topological normal form. 

Expressions for the quantities $m_1,n_1,$ are given in \cref{sec:Ntransform}; they are invariants of the transformation $\tilde f=Mf$ given there.

If $m_1,n_1\neq0$ then we are in class $N_{1,2}$, the first `{\it Bogdanov-Takens}' bifurcation, with the first subscript denoting that this is an underlying fold, and the second that it has codimension 2. We can then normalise \cref{Nr2} to
	\begin{align}\label{N1}
		\tilde f(x,y) = \bb{\begin{array}{c}
			y \\ x^2 \pm xy
		\end{array} }\;, 
	\end{align}
by a simple rescaling 
$(x,y,t)\mapsto(\sfrac{m_1}{n_1^2}x,\sfrac{m_1|m_1|}{n_1^2|n_1|}y,\sfrac{\abs{n_1}}{\abs{m_1}}t)$. 

A general form for higher codimension is also known, namely that any germ $\germ f\in N$ is $(s+1)$-jet geometrically equivalent to 
	\begin{align}\label{Nsjet}
		\tilde f(x,y) = \bb{\begin{array}{c}
			y \\\sum_{i=a}^{s}m_{i}x^{i+1} +  y\sum_{j=b}^{s} n_j x^{j}
		\end{array} }\;, 
	\end{align}
	for some $s=\max(a,b)$, $a,b=1,2,3,...,$ and $m_i,n_j\in \R$%
	; see e.g.\ \cite{dumortier1993,dumortier1991,gh02,takens74sing}. 
	This can be understood quite simply. Having obtained the form \cref{Nr2}, if $m_1$ and/or $n_1$ vanish, the second component has the form $xA(x)+yB(x)$, where $A(x)=m_ax^a+\ord{x^{a+1}}$ and $B(x)=n_bx^b+\ord{x^{b+1}}$; letting $s=\max(a,b)$, the $(s+1)$-jet is then given by \cref{Nsjet}. It may be possible to eliminate some of these terms under geometric equivalence, but this must be studied on a case-by-case basis and is left for future work. For topological equivalence this has been done up to $s=3$ as given below.

We can denote the individual classes that make up the branch $N$ by $N_{p,r}$, where $p$ denotes the codimension of their underlying catastrophe (fold $p=1$, cusp $p=2$, and so on), and $r\ge p$ denotes their topological codimension. Their unfoldings have been derived across a number of works. The class $N_{1,2}$ has an unfolding 
	\begin{align}\label{N12unfold}
		F(x,y,\mu_1,\mu_2) = \bb{\begin{array}{c}
			y \\ x^2 \pm xy + \mu_2y+\mu_1
		\end{array} }
	\end{align}
	which we derive in \cref{sec:Nunfold}, consistent with equivalent forms in \cite{arnold72,bog75,takens74sing}. 
The class $N_{1,3}$ appears when $m_1=1$, $n_1=0$, as described in \cite{drs87}, with unfolding
	\begin{align}
		F(x,y,\mu_1,\mu_2,\mu_3) = \bb{\begin{array}{c}
			y \\ x^2 \pm x^3y +\mu_3xy+\mu_2y + \mu_1
		\end{array} }\;.
	\end{align}
Note that $N_{1,2}$ and $N_{1,3}$ are both underlying folds (the collision of two equilibria), but with different codimension. This is due to the fact that they both involve a branch of Hopf bifurcations, but in the latter its criticality can change. Identifying this as an underlying fold perhaps provides clearer nomenclature than \cite{drs87,dumortier1991}, where $N_{1,3}$ is referred to as a `cusp case of codimension 3' due to the cusp shape of the Hopf bifurcation curves in its unfolding (see \cite{dumortier1991}), a nomenclature we avoid here, reserving the term `cusp' for the underlying catastrophe. 
An {\it underlying cusp} (where three equilibria collide) instead occurs in the class $N_{2,3}$, where we have $m_1=0$, $n_1=1$, as described in \cite{dumortier1991}, 
	with unfolding
	\begin{align}
		F(x,y,\mu_1,\mu_2,\mu_3) = \bb{\begin{array}{c}
			y \\ m_2x^3  +n_2x^2y+  n_1 xy  +  \mu_3y+\mu_2x+\mu_1
		\end{array} }\;,
	\end{align}
	where we can scale such that $m_2,n_2=\pm1$, $n_1>0$, with three different cases: focal with $m_2=-1$, $0<n_1<2\sqrt2$; elliptic with $m_2=-1$, $n_1>2\sqrt2$; saddle $m_2=+1$, as described in detail in \cite{dumortier1991}.

\subsection{$Z$ branch (umbilics)}\label{sec:Z}

The final branch in $\mathbb R^2$ consists of germs for which the whole of $Df(0,0)$ vanishes (or more generally where $Df(0,0)$ has corank 2 in $\R^{n\ge3}$). Let $j^2f$ denote the 2-jet of $f$ at the origin. 

\begin{proposition}\label{thm:Z}
	The condition $Df(0,0)=0$ is invariant under transformations of the form \cref{trans}; if it holds then we say $\germ f \in Z$. 
	Any germ $\germ f\in Z$ is 2-jet geometrically equivalent to 
	\begin{align}\label{Z1}
		\tilde f(x,y) &= \bb{\begin{array}{c}
		 			K_1xy+\hf  K_2y^2 \\  \hf L_1 x^2+\hf L_2 y^2
					\end{array} }\;
	\end{align}
	for some $K_1,K_2,L_1,L_2\in\R$, provided 
	$j^2\sq{f\cdot\nabla(\nabla\cdot f)}_\Xi\neq0$ on $\Xi=\cc{(x,y)\;:\;\nabla\cdot j^2f=0}$.  
	\end{proposition}
\begin{proof}
The invariance property is trivial since, if $Df(0,0)=0$, then $f$ has no linear part and no diffeomorphism can create one. The transformation $Mf$ defined in \cref{trans} to obtain the 2-jet \cref{Z1} from a generic vector field $f$ is given by \cref{Ztrans} with \cref{Zcoeffs01}-\cref{Zcoeffshill1} in \cref{sec:Ztransform}; the transformation is valid provided that the zero-divergence line of the 2-jet $j^2f$, given by $\Xi$, is not invariant under the flow, given by $f\cdot\nabla(\nabla\cdot f)|_\Xi\neq0$ up to its 2-jet.
\end{proof}

The germs in \cref{Z1} define the 2-jet of the {\it umbilic} point of a vector field. A crucial quantity in their study is a multiple of the resultant of the two components of $j^2f$, which we call $\det S$ (see \cref{sec:Zdet}), and which is sign invariant under any transformation \cref{trans}. For $f$ this evaluates to
	\begin{align}\label{ZS} 
		\det S=-(a_{20}b_{02}-a_{02}b_{20})^2+4(a_{20}b_{11}-a_{11}b_{20})(a_{11}b_{02}-a_{02}b_{11})\;,
	\end{align}
	and $\det S=-L_1(K_2^2L_1+4K_1^2L_2)$ for \cref{Z1}.

Observe that if $\det S=-L_1(K_2^2L_1+4K_1^2L_2)=0$ then $\tilde f$ factorises as $\tilde f(x,y)=l(x,y)B\cdot(x,y)^T$, where $l(x,y)$ is a linear form and $B$ a constant matrix, constituting a degeneracy. We will deal with this case last. 

If $\det S\neq0$ (giving $L_1(K_2^2L_1+4K_1^2L_2)\neq0$ for \cref{Z1}) then we say $\tilde f\in Z_4$, with the subscript 4 denoting the codimension. We will show in \cref{sec:umbilic} that $Z_4$ is divided into five topological classes: the {\it elliptic umbilics} with a {\it lemon}, {\it star}, or {\it monstar} topology, and the {\it hyperbolic umbilics} with {\it lemon} or {\it star} topology. 

Generically $K_1K_2\neq0$, and we can normalise $K_1=K_2=1$, giving the germ of a generic umbilic as
	\begin{align}\label{Z1generic}
		\tilde f(x,y)&=
		\bb{\begin{array}{c}
		 			xy+\hf y^2 \\  \hf L_1 x^2+\hf L_2 y^2
					\end{array} }\;.
	\end{align}
If $K_2=0\neq K_1$ or $K_1=0\neq K_2$, then we can normalise $L_1=1$ and $L_2=\pm1$, to obtain, respectively,
	\begin{align}\label{Z1hilltops}
		\tilde f(x,y)\;=\;\bb{\begin{array}{c}
		 			K_1xy \\  \hf  x^2\pm\hf  y^2
					\end{array} }\quad {\rm or}\quad
		\bb{\begin{array}{c}
		 			\hf  K_2y^2 \\  \hf  x^2\pm\hf  y^2
					\end{array} }	\;.
	\end{align}
Let us call these the $K_1$-hilltop and $K_2$-hilltop umbilics, respectively. They represent fields with particular geometric (though not topological) degeneracies, as explained below. 
The $K_1$-hilltop can be elliptic ($-$) or hyperbolic ($+$), and covers all of the same topologies as \cref{Z1generic}. 
The $K_2$-hilltop can only be hyperbolic (for either sign), with lemon or star topologies. We will give formulae for the quantities $L_i$ below, and leave expressions for $K_i$ (obtained similarly) to \cref{sec:Ztransform}.

The quantities $L_1,L_2,$ in \cref{Z1generic} are invariants of the transformation $\tilde f=Mf$ as given in \cref{sec:Ztransform} (except when the 2-jet is divergence-free, which fixes $L_2=-1$ but leaves $L_1$ undetermined; see below). They determine the type of the umbilic, and are given by
	\begin{align}\label{L1L2W}
		L_1&=-\frac{W_4(\lambda,\rho)(W_3(\lambda,\rho))^2}{(W_2(\lambda,\rho))^3}\;,\qquad
		L_2=-\frac{W_6(\lambda,\rho)}{W_2(\lambda,\rho)} \;,
	\end{align} 
	in terms of the functions $W_i$, where $W=(W_1,W_2,W_3,W_4,W_5,W_6)^T$ is defined as
	\begin{align}\label{Wfun}
			W(\lambda,\rho)
				&:=\begin{pmatrix}I_3&\lambda I_3\\\rho I_3&I_3\end{pmatrix}
				   \begin{pmatrix}V&0\\0&V\end{pmatrix} \begin{pmatrix}\underline a\\\underline b\end{pmatrix},\\
				V&=\begin{pmatrix}1&-2\rho&\rho^2\\\lambda&-1-\lambda\rho&\rho\\\lambda^2&-2\lambda&1\end{pmatrix},\quad
				   \underline a=\begin{pmatrix}a_{20}\\a_{11}\\a_{02}\end{pmatrix},\quad
				   \underline b=\begin{pmatrix}b_{20}\\b_{11}\\b_{02}\end{pmatrix},\nonumber
	\end{align}
	and
	\begin{align}\label{Wdgroots}
		\rho&=\cc{\rho_*:W_1(\lambda,\rho_*)-W_5(\lambda,\rho_*)=0}\;,\qquad
		\lambda=\cc{\lambda_*:W_1(\lambda_*,\rho)=0}\;,
	\end{align}
	subject to $\det V=(\lambda\rho-1)^3\neq0$ (which corresponds to the first condition in \cref{mapnonsingular}). 
	
	The 2-jet of a vector field $f$ for which $Df(0,0)=0$ is either divergence-free ($\nabla\cdot j^2f\equiv0$), or possesses a zero-divergence line given by $\Xi$ in \cref{thm:Z}, and this plays a critical role in the umbilic geometry. The transformation to \cref{Z1} maps the zero-divergence line $\Xi$ to the $x$-axis, and maps the field's direction there to lie along the $y$-axis. 
	Therefore certain fields that lie in a special position with respect to $\Xi$ cannot be mapped onto \cref{Z1generic} by geometric equivalence, but are represented by other germs whose topologies still lie in $Z_4$. 
	
	One such case occurs when the direction of $f$ on $\Xi$ aligns with one of the rays (lines invariant under the 2-jet) of $f$ through the origin, which corresponds to 
	$W_3(\lambda,\rho)=0\neq W_2(\lambda,\rho)$. 
	These map onto the $K_1$-hilltop in \cref{Z1hilltops}, which, while geometrically non-equivalent to \cref{Z1generic} (except for divergence-free 2-jets, see below), also cover all topological types in $Z_4$. 
	
	Another case occurs when $\det(Dj^2f)=0$ on $\Xi$, which corresponds to 
	$W_2(\lambda,\rho)=0\neq W_3(\lambda,\rho)$. 
	These map onto the $K_2$-hilltop in \cref{Z1hilltops}, which are geometrically non-equivalent to \cref{Z1generic}, and cover only the hyperbolic classes of $Z_4$.

	If the 2-jet of $f$ is divergence-free ($\nabla\cdot j^2f\equiv0$) then the transformation generated by \cref{Wfun} remains valid but $\rho$ is indeterminate. This creates the exceptional situation that $f$ can map onto either the $K_1$-hilltop with $K_1=\mp1$ (at discrete values of $\rho$ for which $W_3(\lambda,\rho)=0$), or onto the generic germ \cref{Z1generic} with $L_2=-1$ (for $\rho$ in open intervals). 
	In the latter case $L_1$ is no longer an invariant; instead it takes every value in the interval $(0,4)$ or in $(-\infty,0)\cup(4,\infty)$, corresponding to $K_1=+1$ and $K_1=-1$ in the $K_1$-hilltop germ, obtained if $\det S>0$ and $\det S<0$, respectively.

	The situation $\lambda\rho=1$ (and hence $\det V=0$) occurs when the field lies tangent to the zero-divergence line $\Xi$ local to the origin, such that $\Xi$ is invariant under the flow of $j^2f$. This violates the condition in \cref{thm:Z} by giving $j^2\sq{f\cdot\nabla(\nabla\cdot f)}_\Xi=0$, and expanding this condition gives precisely $\lambda\rho=1$ by straightforward calculation. In this situation we must alter the transformation generated by \cref{Wfun}. We still map the zero-divergence line $\Xi$ to the $x$-axis, after which $W_4(\lambda',\rho)=0$ (with $\lambda'$ given in \cref{sec:Ztransform}). The germ of $f$ is then 2-jet geometrically equivalent to 
	\begin{align}\label{Z1bad}
	\tilde f(x,y)=\bb{\begin{array}{c}\hf x^2+\hf K_3y^2\\ -xy+\hf y^2\end{array}}\;
	\end{align}
	for some $K_3\in\mathbb R$, and again covers only 3 of the 5 topological classes in $Z_4$. 
	
	For economy of nomenclature we dub \cref{Z1bad} the $K_3$-hilltop, so together with \cref{Z1hilltops}, the `hilltop' umbilics are those special cases whose germs live in one-dimensional $K_i$-families, compared to the generic two-dimensional $(L_1,L_2)$-families of \cref{Z1generic}. 

\bigskip

The $K_1$-hilltops with $K_1=1$ are of particular historical relevance, as they are then germs of gradient fields $(xy,\hf x^2\pm\hf y^2)=\sfrac16\nabla(3x^2y\pm y^3)$. The term `hilltop' was coined for these in \cite{gs84,gs84ii}, and they also appear in \cite{takens74sing} for systems with symmetry under the reflection $x\mapsto-x$. Neither of these works associated them with the umbilics, though they can clearly be identified with the classic $D_4^{+/-}$ hyperbolic/elliptic umbilic catastrophes. 
Note, however, that geometrically these represent the subset of gradient fields that map onto the $K_1$-hilltops (systems whose direction on the zero-divergence line lies along a ray of the 2-jet, as described above). 
More general gradient systems typically satisfy \cref{thm:Z}, and so can be transformed into the non-gradient germ \cref{Z1generic} (the Euclidean gradient property is not invariant under \cref{trans}, although being a gradient with respect to some Riemannian metric is). 

This may have contributed to some of the confusion around the universality of normal forms and unfoldings of gradient systems. 
The hyperbolic case $(xy,\hf x^2+\hf y^2)$ can be transformed smoothly into $(x^2,y^2)$, and this is the example cited by Guckenheimer in \cite{guck73} to show that the unfolding of a potential $U=\sfrac13(x^3+y^3)$ does not completely unfold the gradient vector field $\nabla U=(x^2,y^2)$. 
We see here how incomplete this is as a picture of the vector field umbilic. 
In particular, unfolding the potential $U$ yields only a 3-parameter family, the well-known hyperbolic umbilic catastrophe.

In contrast, unfoldings for $\tilde f\in Z_4$ are given by 4-parameter families, namely
	\begin{align}\label{Z1unfold}
		F(x,y,\mu_1,...,\mu_4) &= \bb{\begin{array}{c}
		 			xy+\hf y^2 +\mu_1\\  \hf L_1 x^2+\hf L_2 y^2+\mu_4y+\mu_3x+\mu_2
					\end{array} }\;,
	\end{align}
	for the generic case \cref{Z1generic}, while we must instead add
	\begin{align}\label{Z1hillfolds}
		...+\bb{\begin{array}{c}
		 			\mu_1\\  \mu_4y+\mu_3x+\mu_2
					\end{array} },\quad
		...+\bb{\begin{array}{c}
		 			\mu_3x+\mu_1\\  \mu_4y+\mu_2
					\end{array} },\quad
		...+\bb{\begin{array}{c}
		 			\mu_3y+\mu_1\\  \mu_4x+\mu_2
					\end{array} },
	\end{align}
	to the $K_1,K_2,K_3$-hilltops, respectively, in \cref{Z1hilltops} and \cref{Z1bad}. 
We derive the bifurcation geometry of \cref{Z1generic} in \cref{sec:umbilic}, as perhaps the first detailed study of the bifurcation structure of an umbilic point in a vector field, and state the topological classes for the hilltop cases.

As with the other branches, $Z_4$ is only the beginning of an infinite hierarchy of bifurcation classes. The next of these is the parabolic umbilic, $Z_5$. If a germ of the form \cref{Z1generic} has $L_1(L_1+4L_2)=0$, then as remarked above, $\tilde f$ factorises as $\tilde f(x,y)=l(x,y)B\cdot(x,y)^T$. We must look at the 3-jet, which must contain a term transverse to $B\cdot(x,y)^T$ on the line $l(x,y)=0$, satisfied by 
	\begin{align}\label{Z2generic}
		\tilde f(x,y) &= \bb{\begin{array}{c}
		 			xy+\hf  y^2 \\  \hf L_1 x^2+\hf L_2 y^2+\sfrac13x^3
					\end{array} }\;
	\end{align}
for $L_2\neq0$, with unfolding
		\begin{align}\label{Z2unfold}
		F(x,y,\mu_1,...,\mu_5) &= \bb{\begin{array}{c}
		 			xy+\hf  y^2 +\mu_1\\  \hf (\mu_5+L_1) x^2+\hf L_2 y^2+\sfrac13x^3+\mu_4y+\mu_3x+\mu_2
					\end{array} }\;.
	\end{align}
	We leave the analogous parabolic cases for the hilltops, and other higher-codimension cases, to future work.


\section{The umbilic vector field }\label{sec:umbilic}

The umbilic is well understood as a singularity of surfaces or potential functions, and of notable physical importance. Striking images of umbilics can be observed, for instance, in light diffraction through droplets or thin films, e.g.\ \cite{berrynye79,berry89,nye79symbolic}, phase holograms \cite{sun23}, gravitational lensing \cite{lenscat26}, and visual imaging itself \cite{polyopia22,berry21mirrors}. 
To our knowledge, however, the notion of umbilics was not extended to general vector fields until recently, in \cite{j24cat,j25cat}. There are compelling reasons for doing so. 

In a potential function $U:\mathbb R^2\to\mathbb R$ the umbilic point is a place where the Hessian matrix of second derivatives vanishes. This corresponds to the vanishing of the Jacobian of the planar vector field $f=\nabla U$. It is essentially this property that we use to identify the umbilic points of vector fields, as in \cref{thm:Z}. Below we will see how this is justified by their bifurcation geometry. We take what may be the first detailed look at the bifurcation structure of the vector field umbilic \cref{Z1}, which shows all of the well-known geometry of the umbilic familiar from catastrophe theory, albeit in a parameter space one dimension larger. We then look in \cref{sec:Zclasses} at how these split into five topological classes for general vector fields, whose forms we summarise in \cref{sec:Zfinal}.

\newcommand{\ma}{{\alpha}}
\newcommand{\mb}{{\beta}}
\newcommand{\mc}{{\gamma}}
\newcommand{\md}{{\epsilon}}

\subsection{Bifurcation sets}\label{sec:Zbifs}

Take the unfolding \cref{Z1unfold}. It will be more convenient here to relabel $(\mu_1,\mu_2,\mu_3,\mu_4)=(\ma,\mb,\md,\mc)$, and so study the unfolding
\begin{align}\label{Z1unfoldp}
	F(x,y)&=\bb{\begin{array}{c}
			xy+\hf y^2+\ma\\
			\hf L_1x^2+\hf L_2y^2+\mc y+\md x+\mb
			\end{array}}\;.
\end{align}
The umbilic lies at $(\ma,\mb,\mc,\md)=0$, with sets of folds, double folds, and cusps emanating from it, found as follows. 

First parameterise the family of equilibria ($F=0$) of \cref{Z1unfoldp} as
\begin{align}
	\ma_{eq}(x,y,\mc,\md)&:=-xy-\hf y^2\;,\\
	\mb_{eq}(x,y,\mc,\md)&:=-\hf L_1x^2-\hf L_2y^2-\mc y-\md x\;.
\end{align}
%
Folds then occur where
\begin{align}\label{ellcone}
	0&=\op B_1:
		=\abs{\frac{\partial F}{\partial(x,y)}}
		=\abs{\begin{array}{cc}
		y	&	x+y\\ L_1x+\md	& L_2y+\mc
		\end{array}}\nonumber\\
	&=y(L_2y+\mc)-(x+y)(L_1x+\md)	\nonumber\\
	&=L_1\bb{u_f^2-sv_f^2-\bb{u-u_f}^2+s\bb{v-v_f}^2}
\end{align}
the last line being obtained by substituting $(x,y)=(u+v\sqrt{|K|},-2v\sqrt{|K|})$, and defining
\begin{align}
		(u_f,v_f)=\sfrac{-1}{2L_1}\bb{\md,(\md-2\mc)\sigma_K\sqrt{|K|}}\;,\quad
		K=\sfrac{L_1}{L_1+4L_2}\;,\quad \sigma_K=\sign(K)\;.
\end{align}
Solving \cref{ellcone}, we find that folds occur where $\mc=\mc_{fl}(x,y,\md)$, and
\begin{align}\label{Zgammafold}
	\mc_{fl}(x,y,\md)&:=\sfrac{(L_1x+\md)(x+y)-L_2y^2}{y}\;,
\end{align}
allowing us to analyse the fold set as a 3-dimensional $(x,y,\md)$-parameterised volume
\[
	(\ma,\mb,\mc,\md)=\bb{\ma_{eq}(x,y,\mc_{fl}(x,y,\md),\md),\;\mb_{eq}(x,y,\mc_{fl}(x,y,\md),\md),\;\mc_{fl}(x,y,\md),\;\md}.
\]

\begin{figure}[h!]\centering
	\includegraphics[width=0.85\textwidth]{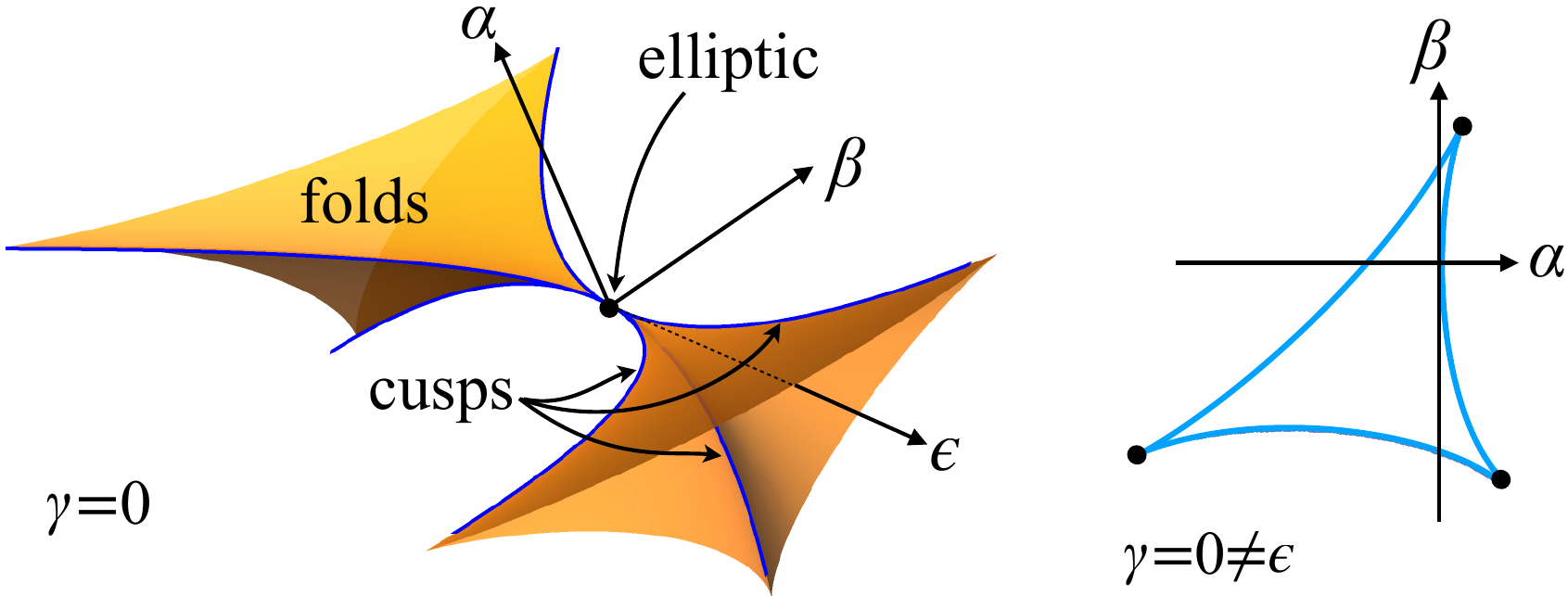}\vspace{-0.2cm}
	\caption{\small\sf Elliptic catastrophe set, which kinks along three sets of cusps, meeting at the umbilic. Left: shown in $(\ma,\mb,\md)$ space with $\mc=0$. Right: a section at fixed $\md$.
	}\label{fig:ellipticsurfs}
\end{figure}

\begin{figure}[h!]\centering
	\includegraphics[width=0.85\textwidth]{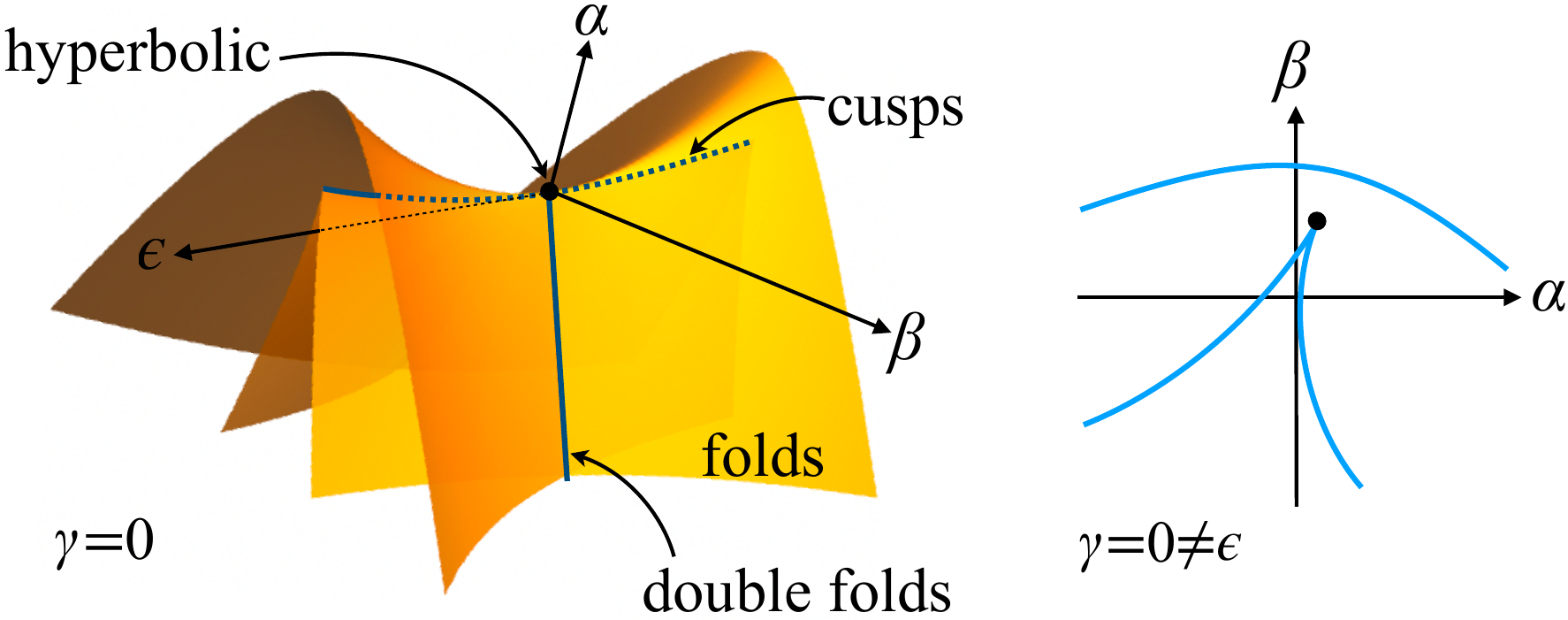}\vspace{-0.2cm}
	\caption{\small\sf Hyperbolic catastrophe set, which kinks along one set of cusps, meeting at the umbilic. The surface is double-sheeted, branching at two sets of double folds. 
	}\label{fig:hypersurfs}
\end{figure}

A more useful way to visualise the fold set is suggested by the analysis of the umbilic catastrophe in \cite[p.~181, Fig.~9.14]{ps96}. Reparameterise the fold set from \cref{ellcone} as 
\begin{align}
	{\rm if}\;\;K<0\;:\quad
	(u,v)&=(u_f,v_f)+\sqrt{u_f^2+v_f^2}\bb{\cos\theta,\sin\theta}
	\nonumber\\
	{\rm if}\;\;K>0\;:\quad
	(u,v)&=(u_f,v_f)\pm\mbox{\small$
			\begin{cases}
				\sqrt{u_f^2-v_f^2}\bb{\cosh\phi,\sinh\phi}\;\;{\rm if}\;\;u_f^2>v_f^2\;,\\
				\sqrt{v_f^2-u_f^2}\bb{\sinh\phi,\cosh\phi}\;\;{\rm if}\;\;u_f^2<v_f^2\;,
			\end{cases}
			$}
\end{align}
for $\theta\in[0,2\pi)$, $\phi\in\R$. 
This provides the fold set as the $(\theta,\mc,\md)$-parameterised volume 
\begin{align*}
	(\ma,\mb,\mc,\md)=\bb{\ma_{fl}(\theta,\mc,\md),\beta_{fl}(\theta,\mc,\md),\mc,\md}\;,
\end{align*}
where
\begin{align}\label{foldsurf}
	\alpha_{fl}(\theta,\mc,\md)&=2\sqrt{|K|}uv\nonumber\\
	\beta_{fl}(\theta,\mc,\md)&=-\hf L_1(u^2+\sigma_K v^2)-L_1\sqrt{|K|}uv-\md u-(\md-2\mc)\sqrt{|K|}v\;.
\end{align}
These surfaces are depicted in \cref{fig:ellipticsurfs} and \cref{fig:hypersurfs}, and show the classic features of the umbilic bifurcation sets found in catastrophe texts such as \cite{ps96}. 

The two sheets of the fold set around the hyperbolic umbilic intersect where $u_f^2-v_f^2=0$, hence where $\sfrac{\mc}{\md}=\hf\pm\hf/\sqrt{|K|}$, as seen in \cref{fig:hypersurfs}, creating double folds --- points in parameter space at which folds occur at two different coordinates $(x,y)$ simultaneously. This does not happen in the elliptic case. 

The deltoid shape of the fold set in the elliptic case creases to form cusps as shown in \cref{fig:ellipticsurfs}, as does one of the fold sheets in the hyperbolic case, as shown in \cref{fig:hypersurfs}. To find these we evaluate $\op B_{2,1}=0$ (or $\op B_{2,2}=0$) using the functions given in \cref{sec:Kcats}, writing $ F=(f_1,f_2)$ to give
\begin{align}\label{Zcusp}
	0&=\op B_{2,2}:=\abs{\frac{\partial(f_1,\op B_1)}{\partial(x,y)}}\nonumber\\&
		=\mbox{\footnotesize$\abs{\begin{array}{cc}
		 y	&	x+y	\\  -\md-L_1(2x+y)	&-\md-L_1x+2L_2y+\mc	
		\end{array}}$}
\end{align}
with solution, substituting $\mc=\mc_{fl}(x,y,\md)$ from \cref{Zgammafold}, 
\begin{align}\label{Zdeltacusp}
	\md=\md_{cs}(x,y)&:=-\sfrac{3L_1x(x+y)+(L_1+L_2)y^2}{2x+y}\;.
\end{align}

\begin{figure}[h!]\centering
	\includegraphics[width=0.9\textwidth]{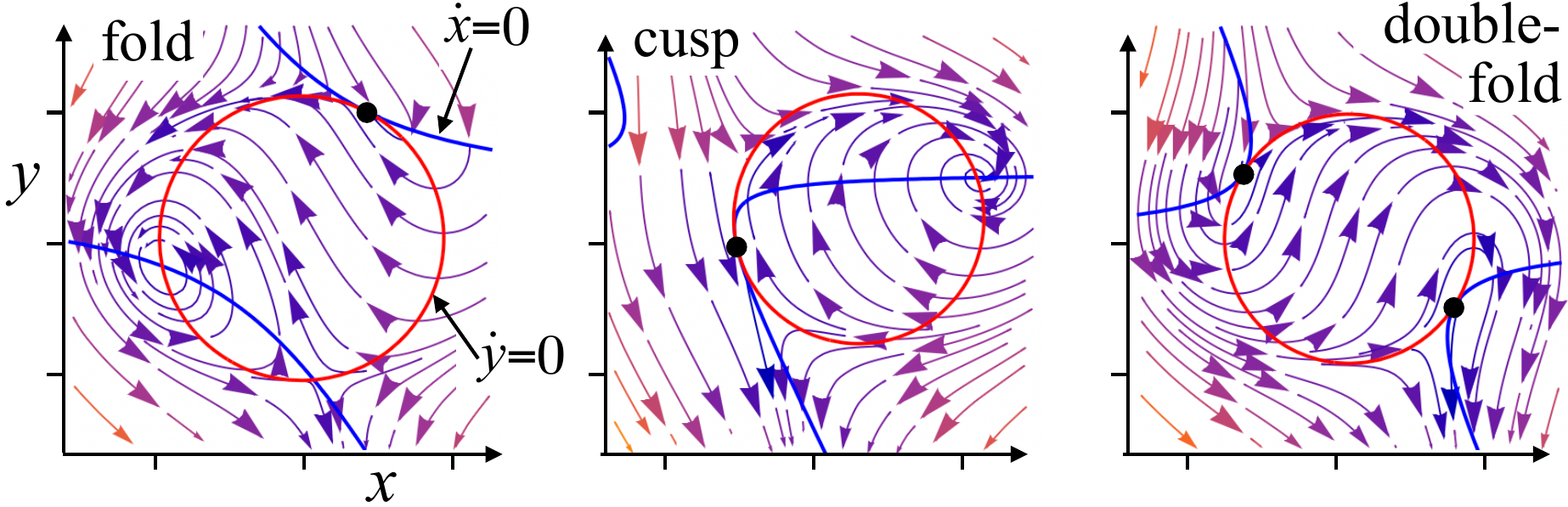}\vspace{-0.2cm}
	\caption{\small\sf Bifurcations around a hyperbolic umbilic, with $L_1=L_2=-2$ and
		showing a fold, a cusp, and a double fold at the respective $(\ma,\mb,\mc,\md)$ values: 
		$(-6, 10, -2, 1)$, $(\sfrac{3}{10},-\sfrac{93}{25},-\sfrac{98}{75},\sfrac{76}{15})$, and 
		$(\sfrac{9}{4}(-5+3\sqrt5),\sfrac{9}{2}(5-\sqrt5), 0, 0)$. 
		(We revisit this case for $(\ma,\mb,\mc,\md)=0$ in \cref{fig:umtable}$(d)$). 
		Blue and red curves are nullclines of $F$. 
	}\label{fig:umfoldcusp}
\end{figure}

The 2-dimensional sheets of cusps in the elliptic case, or of cusps and double folds in the hyperbolic case, and the 3-dimensional volumes of folds, all meet at the umbilic at the origin of $(\ma,\mb,\mc,\md)$ space. 
\Cref{fig:umfoldcusp} shows examples of a fold, cusp, and double fold near a hyperbolic umbilic. 
%

%

\subsection{Subtypes of the elliptic and hyperbolic}\label{sec:Zclasses}


The hyperbolic and elliptic distinction is not sufficient to define topological classes. They divide further into distinct cases with either one or three rays through the origin, and different rotations of the flow around the singularity. 

\begin{figure}[h!]\centering
	\includegraphics[width=0.85\textwidth]{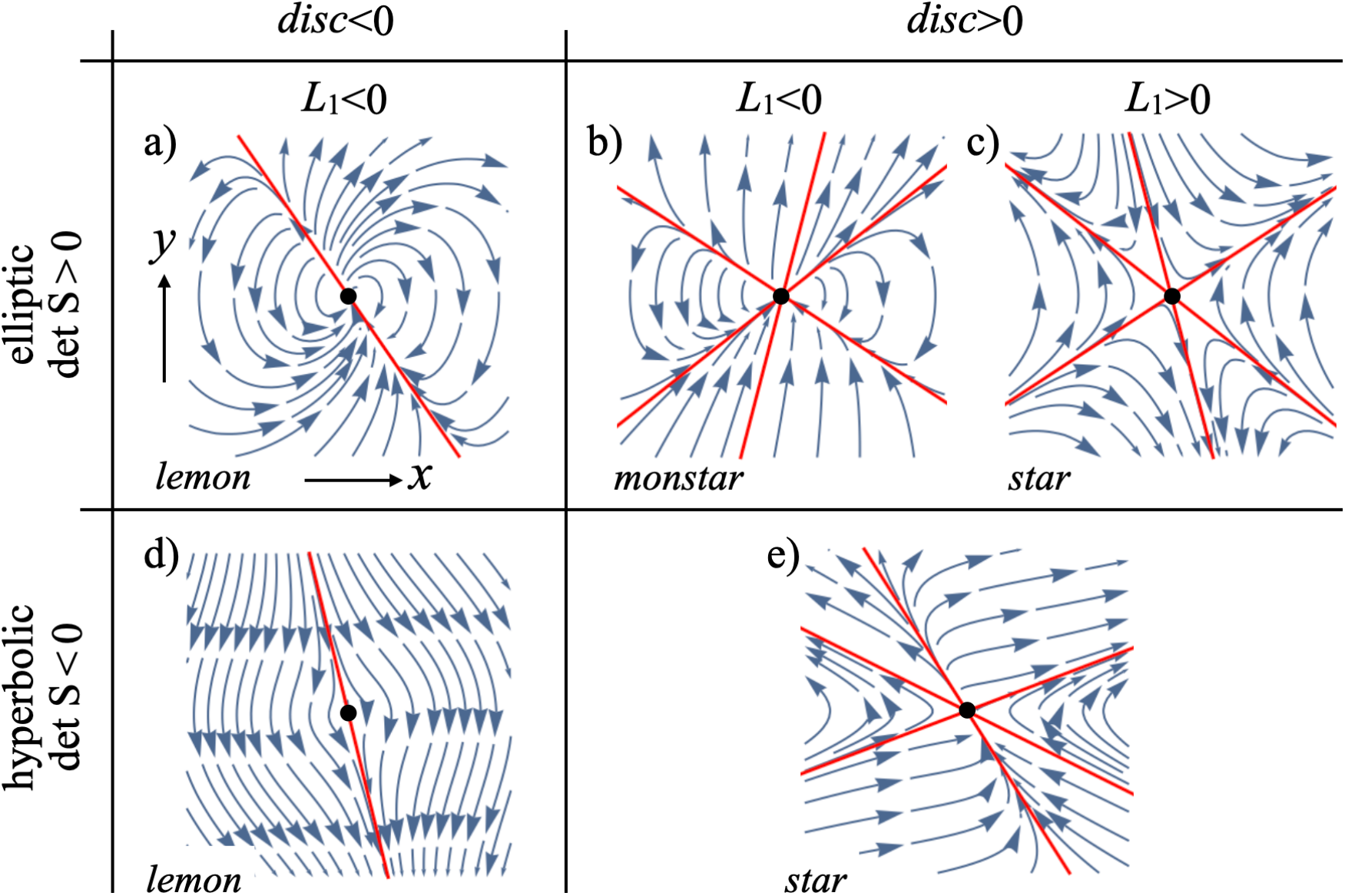}\vspace{-0.2cm}
	\caption{\small\sf Phase portraits of an umbilic germ: (a-c) elliptic, (d-e) hyperbolic. 
	Parameters $(\ma,\mb,\mc,\md)=0$ with $(L_1,L_2)$ values: 
		a) $(-2,2)$; 
		b) $(-2,6)$; 
		c) $(2,-2)$; 
		d) $(-2,-2)$; 
		e) $(0.3,0.3)$. 
	Red lines show rays through the singularity. 
	}\label{fig:umtable}
\end{figure}

The hyperbolic/elliptic type is related to the quadratic {\it determinant} of the field, the number of rays to a {\it quadratic discriminant}, and the rotation of the flow to a topological index of $\pm2$ or $0$. Putting these together we will obtain the classes to be illustrated in \cref{fig:umtable}. 
The quantities that delineate the classes are not simply $L_1$ and $L_2$, but functions of them that describe both the type of the two-component polynomial \cref{Z1generic} and the topology of the quadratic field around $0$. 

\subsubsection{The quadratic determinant}\label{sec:Zdet}

A scalar binary quadratic function is elliptic, hyperbolic, or parabolic, depending on whether the determinant of its Hessian matrix is positive, negative, or zero. These types extend to planar binary quadratic maps as follows (see e.g.\ \cite{montaldi21} for an excellent description of this). The two components of \cref{Z1generic} span a plane, the {\it pencil of quadratic forms} $\cc{(\lambda_1,\lambda_2)\in\R^2\;:\;S_{\lambda_1\lambda_2}=H_1\lambda_1+H_2\lambda_2}$, where $H_1,H_2,$ are the Hessian matrices of the two components of \cref{Z1generic}. The classification depends on whether this intersects the cone $\cc{(a,b,c)\in\R^3\;:\;ac=b^2}$ transversally (hyperbolic), at a single point (elliptic), or tangentially (parabolic), representing quadratics $ax^2+2bxy+cy^2$ over the space $(x^2,2xy,y^2)$. Hence we calculate
\begin{align}
	S_{\lambda_1\lambda_2}&=\bb{\begin{array}{cc}0&1\\1&1\end{array}}\lambda_1
				+\bb{\begin{array}{cc}L_1&0\\0&L_2\end{array}}\lambda_2\nonumber\\\Rightarrow\qquad
	\det S_{\lambda_1\lambda_2}&=-\lambda_1^2+L_1L_2\lambda_2^2+L_1\lambda_1\lambda_2\;.
\end{align}
The determinant $\det S_{\lambda_1\lambda_2}$ is therefore itself a quadratic form in $\lambda_1,\lambda_2$, whose Hessian is
\begin{align}
	S&=\bb{\begin{array}{cc}-2&L_1\\L_1&2L_1L_2\end{array}}\nonumber\\\Rightarrow\quad
	\det S&=-4L_1(L_2+\sfrac14L_1)\;.
\end{align}
If the quantity $\det S$ is positive, negative, or zero, then the planar binary quadratic germ $\tilde f$ in \cref{Z1generic} is of elliptic, hyperbolic, or parabolic type, respectively. 
(The quantity $-\sfrac1{16}\det S$ is the resultant, or Sylvester determinant, of the two components of \cref{Z1generic}.)

\subsubsection{The quadratic discriminant}\label{sec:Zdisc}

The germ $\tilde f$ in \cref{Z1generic} may have one or three rays (invariant lines, or nonlinear eigendirections) through the origin, representing two distinct topological situations. We can find them simply by looking for a particular local solution $\bb{x(t),y(t)}=(\omega,1)\mu(t)$ for some differentiable function $\mu$, which, substituted into $(\dot x,\dot y)=\tilde f(x,y)$ with $\tilde f$ given by \cref{Z1generic}, gives
\begin{align}\label{Zdiscode}
	\dot x(t)&=\omega\dot\mu=(\omega+\hf)\mu^2\;,\nonumber\\
	\dot y(t)&=\dot\mu\;\;=\hf (\omega^2L_1+L_2)\mu^2\;,
\end{align}
and this rearranges to give a cubic equation for $\omega$, 
\begin{align}\label{Zdisccubic}
	\omega\dot\mu/\mu^2&=\omega+\hf=\hf\omega (\omega^2L_1+L_2)\nonumber\\\Rightarrow\qquad
	0&=L_1\omega^3+(L_2-2)\omega-1\;.
\end{align}
Therefore \cref{Zdiscode} can have 1 or 3 solutions, in which $\omega$ takes 1 or 3 real values solving \cref{Zdisccubic}, which we label $\omega=\omega_i$ for $i=1$ or $i=1,2,3$.
There are three distinct solutions if the discriminant 
\begin{align}
	\operatorname{disc}&=-L_1\bb{27L_1+4(L_2-2)^3}\;
\end{align}
of the cubic \cref{Zdisccubic} is positive, otherwise there is one. We do not need the solutions explicitly, but solving \cref{Zdiscode} shows that they are given by $\bb{x(t),y(t)}=(\omega_i,1)\mu_i(t)$ where $\mu_i(t)={\mu_0}/\bb{1-\mu_0(1+\sfrac{1}{2\omega_i})t}$. 

\subsubsection{The topological index}\label{sec:Ztop}

The last thing we must calculate to fully classify the umbilic fields \cref{Z1generic} is their topological index, i.e.\ how much the vector field rotates as we make a circuit of the singularity at $0$. Letting $(x,y)=r(\cos\theta,\sin\theta)$ and $\tilde f=(f_1,f_2)$, we can calculate this using the integral
\begin{align}
	\operatorname{ind}&=\sfrac1{2\pi}\oint_C d\operatorname{arg}(\tilde f)	
	    =\sfrac1{2\pi}\oint_C\frac{ f_1d f_2- f_2d f_1}{ f_1^2+ f_2^2}	\nonumber\\
	    &=\begin{cases}2\sign(L_2)&{\rm if}\;\;L_1L_2<0,\;|L_1|<4|L_2|,\\0&{\rm otherwise}.\end{cases}	
	    \end{align}
The result is obtained by geometric inspection rather than explicit calculation of the integral, noting that the first component $f_1=xy+\hf y^2$ changes sign at $y=0$ and $y=-2x$, on which lines the second component $f_2=\hf L_1x^2+\hf L_2y^2$ becomes $\hf L_1x^2$ or $\hf(L_1+4L_2)x^2$. Thus we have:
 \begin{itemize}
 	\item if $L_1(L_1+4L_2)>0$ the topological index is $\operatorname{ind}=0$ (no complete rotations), 
 	\item if $L_1<0<L_1+4L_2$ the topological index is $\operatorname{ind}=+2$ (two anticlockwise rotations),   
 	\item if $L_1+4L_2<0<L_1$ the topological index is $\operatorname{ind}=-2$ (two clockwise rotations),
\end{itemize}
as can be seen in \cref{fig:umtable}.

\subsection{The five topological classes of elliptic and hyperbolic umbilics}\label{sec:Zfinal}

\begin{figure}[h!]\centering
	\includegraphics[width=0.56\textwidth]{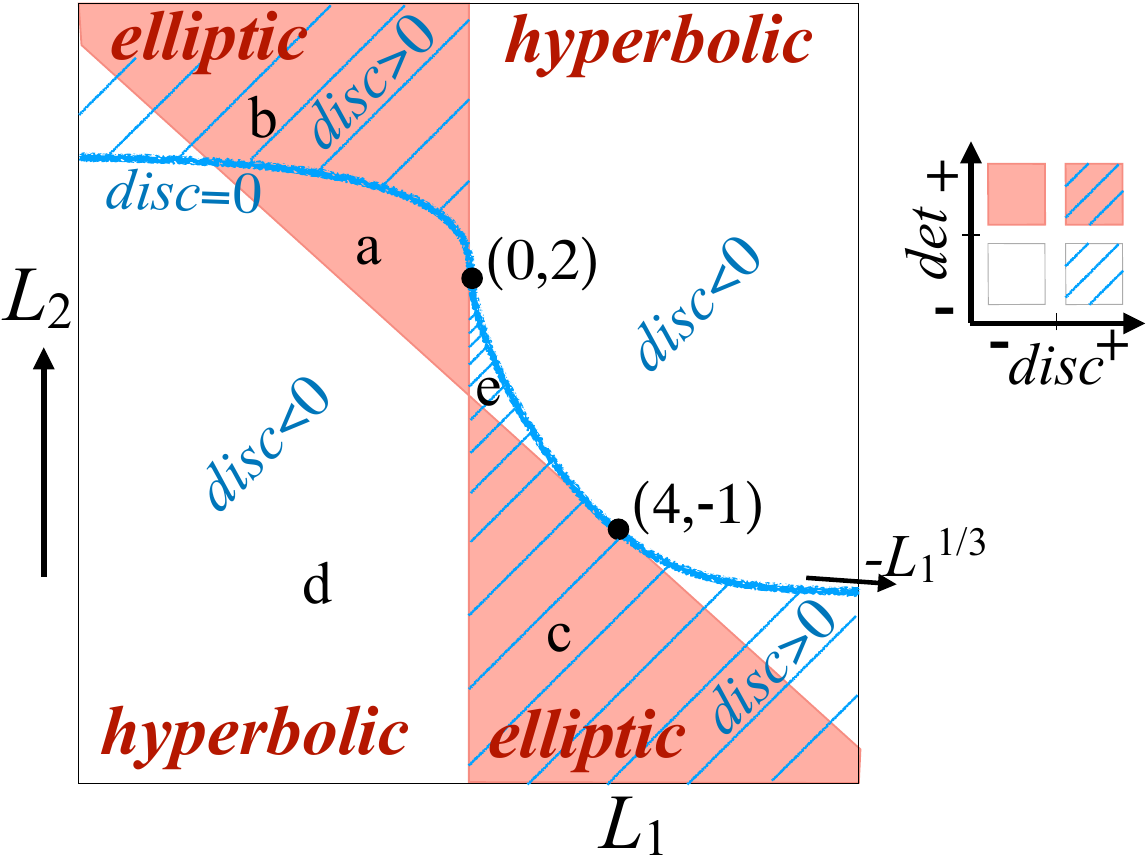}\vspace{-0.2cm}
	\caption{\small\sf Regions of positive/negative determinant and discriminant in $(L_1,L_2)$ space. Labels a-e indicate the regions where the examples from \cref{fig:umtable} lie. 
	}\label{fig:contour}
\end{figure}

The $\det S$ and $\operatorname{disc}$ conditions partition the $(L_1,L_2)$ plane into different classes as shown in 
\cref{fig:contour}. Taking into account the topological index, we will show that this delineates five distinct topological classes. 

The classic umbilic catastrophes are associated with configurations dubbed the {\it lemon}, {\it star}, and {\it monstar} (a mixture of the le{\it mon} and {\it star}) in
\cite{hannay77,nye78}. These have key features that allow us to extend them to the vector field umbilics here. The lemon has a single ray through the origin, the star and monstar have three. The star and monstar have negative and positive topological index, respectively, but here we also permit the index to be zero. 

Based on the rays and topological indices found in \cref{sec:Zclasses}, the three quantities $\det S$, $\operatorname{disc}$, and $\operatorname{ind}$ therefore separate $Z_4$ into five classes 
$$\cc{Z^{ell}_{lemon},Z^{ell}_{monstar},Z^{ell}_{star},Z^{hyp}_{lemon},Z^{hyp}_{star}}\subset Z_4\;,$$ 
based on whether they are elliptic or hyperbolic, and lemon, star, or monstar:
\begin{itemize}
	\item $Z^{ell}_{lemon}$, the {\it lemon elliptic} where $\det S>0$ and $\operatorname{disc}<0$ (1 ray, index $+2$),
	\item $Z^{ell}_{monstar}$, the {\it monstar elliptic} where $\det S>0$ and $\operatorname{disc}>0$ and $L_1<0$ (3 rays, index $+2$);
	\item $Z^{ell}_{star}$, the {\it star elliptic} where $\det S>0$ and $\operatorname{disc}>0$ and $L_1>0$ (3 rays, index $-2$);
	\item $Z^{hyp}_{lemon}$, the {\it lemon hyperbolic} where $\det S<0$ and $\operatorname{disc}<0$ (1 ray, index 0),
	\item $Z^{hyp}_{star}$, the {\it star hyperbolic} where $\det S<0$ and $\operatorname{disc}>0$ (3 rays, index 0).
\end{itemize}
The stability of $Z^{ell}_{lemon},Z^{ell}_{monstar},Z^{ell}_{star},Z^{hyp}_{lemon},Z^{hyp}_{star},$ as topological classes follows from results in \cite{dum77} (where blow-up is used to prove the stability of representative forms equivalent to these). 
We have only analysed the equilibrium bifurcation sets here, for comparison to the classic umbilic catastrophes. A complete bifurcation analysis will add to these the sets of local Hopf and Bogdanov-Takens bifurcations that truly distinguish the vector field umbilics from their catastrophic progeny. These illustrations are straightforward but lengthy, and left to future work.

\begin{figure}[h!]\centering
	\includegraphics[width=0.85\textwidth]{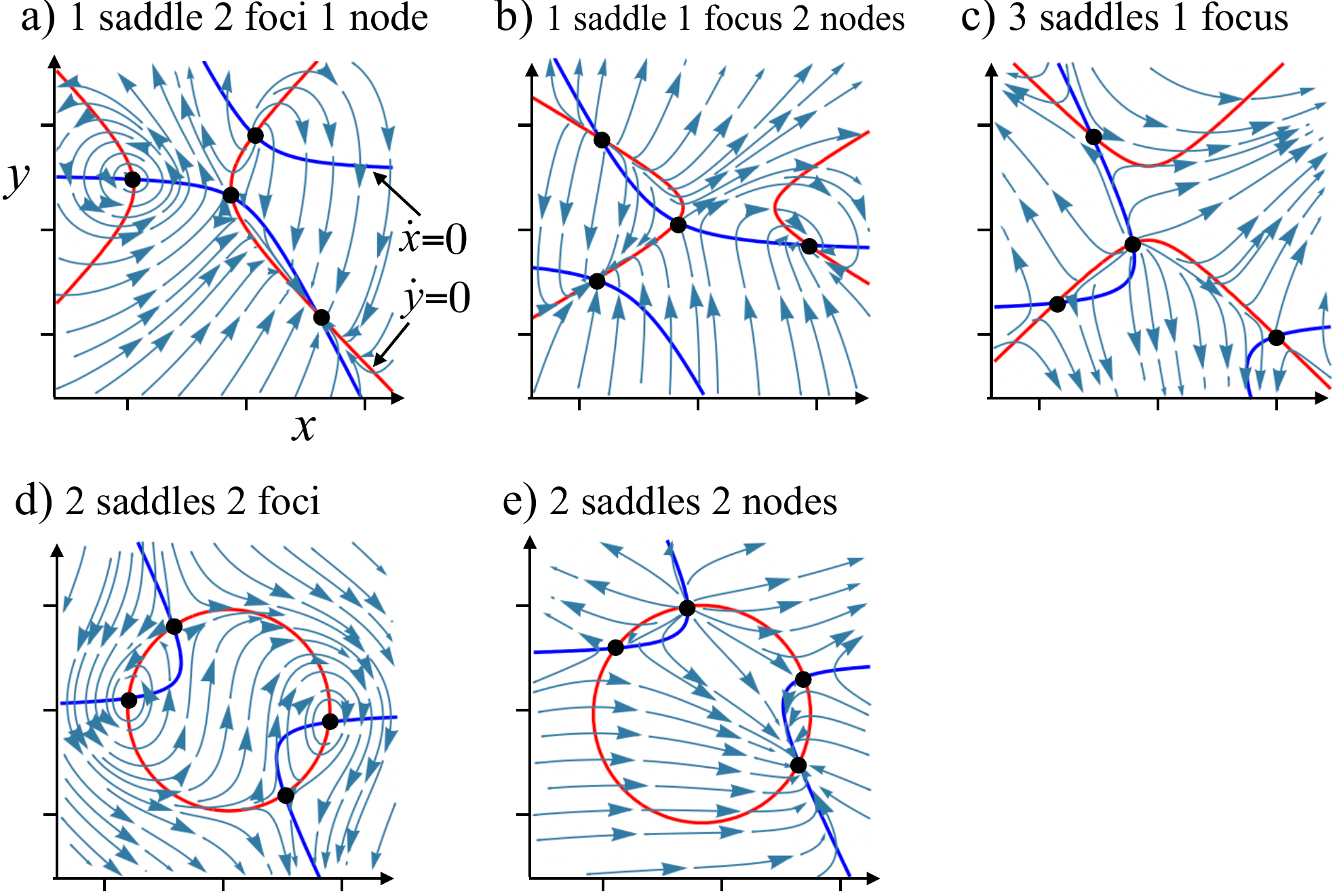}\vspace{-0.2cm}
	\caption{\small\sf Equilibria around different umbilics, with parameters $L_1,L_2$ corresponding to (a)-(e) in \cref{fig:umtable} and with $(\ma,\mb,\mc,\md)$ values: 	
		a) $(-1, -3, 1, -5)$; 
		b) $(-0.5, 0.5, -5, 3)$; 
		c) $(0.5, -3, 4, 1.5)$; 
		d) $(1, 9, 0, 0)$; 
		e) $(1, -1, 0.5, 0.3)$. 
	}\label{fig:umtypes}
\end{figure}

An example of the flow fields given by \cref{Z1generic} in each class is depicted in \cref{fig:umtable}. 
These different classes of course have distinct unfoldings, clearly reflected in the types of equilibria found under perturbation. In the hyperbolic case we always have two saddles. In the elliptic case, perturbing the lemon or monstar gives one saddle, and perturbing the star gives three. Examples of each are shown in \cref{fig:umtypes}. It follows that under perturbation the elliptic case always has 2 or 4 equilibria, while the hyperbolic case can have 0, 2, or 4 equilibria (counting multiple roots).

Similar analysis can be carried through for the hilltop umbilics \cref{Z1hilltops} and \cref{Z1bad}, and one finds:
\begin{itemize}
	\item The $K_1$-hilltop $(K_1xy,\hf x^2+\hf y^2)$ is hyperbolic, lying in $Z^{hyp}_{lemon}$ if $K_1<\sfrac12$ and $Z^{hyp}_{star}$ if $K_1>\sfrac12$. 
	\item The $K_1$-hilltop $(K_1xy,\hf x^2-\hf y^2)$ is elliptic, lying in $Z^{ell}_{lemon}$ if $K_1<-\sfrac12$, $Z^{ell}_{monstar}$ if $-\sfrac12<K_1<0$, and $Z^{ell}_{star}$ if $K_1>0$. 
	\item The $K_2$-hilltop $\hf(K_2y^2, x^2\pm y^2)$ is hyperbolic for both signs; with the `$-$' sign it lies in $Z^{hyp}_{star}$ if $K_2^2<\sfrac{4}{27}$, and otherwise it lies in $Z^{hyp}_{lemon}$. 
	\item The $K_3$-hilltop $(\hf x^2+\hf K_3y^2, -xy+\hf y^2)$ lies in $Z^{ell}_{star}$ for $K_3<-\sfrac14$, $Z^{hyp}_{star}$ for $-\sfrac14<K_3<\sfrac1{12}$, and $Z^{hyp}_{lemon}$ for $K_3>\sfrac1{12}$. 
\end{itemize}

Note that the lemonstar classification here differs from its original usage for umbilic points in potentials or surfaces, e.g.\ \cite{hannay77}, where it characterises the arrangement of principal curvature lines and is associated with topological indices $\pm\hf$ or $0$. Here, instead, we apply the classification to the arrangement of flow lines, with topological indices $\pm2$ or $0$, as this seems the more natural choice for vector fields. 

Note also that, by a well-known result \cite{a78}, the index of a gradient system satisfies $\operatorname{ind}\le1$; since the index is a topological (hence also geometric) invariant, gradient systems admit only three of these topologies: $Z^{ell}_{star}$, $Z^{hyp}_{lemon}$, and $Z^{hyp}_{star}$.

\bigskip
\section{Contact ($\op K$) equivalence and underlying catastrophes}\label{sec:Kcats}

\newcommand{\Mm}{N}

The scheme above arose as a continuation of work to characterise the {\it underlying catastrophes} of vector fields, begun in \cite{j22cat}. We recount these briefly here, partly because they play a role in what appears above, and partly because we use them in the following section to obtain the unfoldings of the normal form germs found above. 

Underlying catastrophes are essentially the bifurcations of equilibria of vector fields observed when neglecting their flow topologies entirely. They give a convenient method for making a first pass in finding topological bifurcations, by using contact equivalence to look only at bifurcations of equilibria (Lyapunov-Schmidt reduction as used in \cite{gs84} starts from a similar idea), after which deeper local study can be made to distinguish topological classes. The ZINGO classification above, achieved using geometric equivalence, provides the practical steps to complete this.

Contact equivalence is defined by a simpler form of the relation \cref{trans}. 
\begin{definition}\label{def:K}
	Two vector field germs $f : (\R^n,\ve u_0) \to \R^n$ and $\hat f : (\R^n,\ve x_0) \to \R^n$ are said to be contact equivalent if there is a local diffeomorphism germ $\Phi:(\R^n,\ve u_0)\to(\R^n,\ve x_0)$ and an $n\times n$ matrix germ $\Mm:(\R^n,\ve x_0)\to\R^{n\times n}$ with $\Mm(\ve x_0)$ invertible, 
	 such that 
	\begin{align}\label{Ktrans}
		\hat f(\ve x) = \Mm(\ve x) \cdot f \bb{\Phi^{-1}(\ve x)}\;.
	\end{align}
\end{definition}
Observe that \cref{trans} and \cref{Ktrans} both have the form $\tilde f\bb{\Phi(\ve u)}=A(\ve u)f(\ve u)$ for a coordinate change $\Phi$ and an invertible matrix germ $A$. In geometric equivalence the matrix is tied to the coordinate change, $A=\psi\,D\Phi$ with $\psi>0$, so that vectors transform as tangent vectors and orbits are carried onto orbits. In contact equivalence $A=N\circ\Phi$ is an arbitrary invertible matrix, independent of $\Phi$, so that only the zero set of $f$ and its order of contact are preserved, not the flow. Every geometric equivalence is therefore a contact equivalence, with $N=(\psi\,D\Phi)\circ\Phi^{-1}$, but not the converse, hence contact equivalence classes are coarser, which is why, for example, the entire $O$ branch consists of contact-equivalent Morse points (\cref{sec:unfold}).

The convenience of underlying catastrophes lies in the simplicity of the conditions that define them, as a natural extension of the conditions that define Thom's elementary catastrophes to $n$ dimensions (again here we take just $n=2$; the general conditions are given in \cite{j22cat,j23bgconditions}). They characterise the order of contact of $f$ with the level set $0$ in a manner invariant under \cref{Ktrans}, by evaluating a sequence of matrix determinants. For $f=(f_1,f_2):\R^2\to\R^2$, writing $\nabla=(\sfrac{\partial\;}{\partial x_1},\sfrac{\partial\;}{\partial x_2})$, these are defined iteratively as
	\begin{align}\label{Bcorank1}
		&\op B_1=\det\sq{\nabla f_1,\nabla f_2}\;,\quad\mbox{(the Jacobian)}\nonumber\\
		&\op B_{2,1}=\det\sq{\nabla\op B_1,\nabla f_2}\;,	
			&&	 \op B_{2,2}=\det\sq{\nabla f_1,\nabla\op B_1}\;,\nonumber\\
		&\op B_{3,k_11}=\det\sq{\nabla\op B_{2,k_1},\nabla f_2}\;,		
			&& 	\op B_{3,k_12}=\det\sq{\nabla f_1,\nabla\op B_{2,k_1}}\;,\nonumber\\		&\vdots&&\vdots\nonumber\\
		&\op B_{r,k_1..k_{r-2}1}=\det\sq{\nabla\op B_{{r-1},k_1..k_{r-2}},\nabla f_2}\;,  
			&&\op B_{r,k_1..k_{r-2}2}=\det\sq{\nabla f_1,\nabla\op B_{r-1,k_1..k_{r-2}}}\;,
	\end{align}
	for every combination given by taking $k_i\in\cc{1,2}$ for each $i$. 
	Then we have the following.

\begin{definition}\label{def:B}
	If 
	\begin{align}\label{Bcon}
		f=\op B_1=\op B_{2,k_1}=...=\op B_{r,k_1..k_{r-1}}=0\neq\op B_{r+1,k_1..k_{r}}
	\end{align}
	evaluated at some point $x=x_*$ for some $r\ge1$ and all $k_i\in\cc{1,2}$, then $x_*$ is a corank-1 underlying catastrophe of codimension $r$. 
\end{definition}

We have seen these determinant functions $\op B$, for instance, in \cref{sec:G} in the fold coefficient $q_1$ in equation \cref{q1andB}, and we made use of them in \cref{sec:Zbifs} to find the cusps in equation \cref{Zcusp}. 

In fact, in the typical case where any $n-1$ of the vectors $\cc{\nabla f_1,...,\nabla f_n}$ are linearly independent, we only need to make one choice of the indices $\cc{k_1...k_r}$ in \cref{def:B}, e.g.\ choose all $k_i=1$ and solve $\op B_1=\op B_{2,1}=...=\op B_{r,1..1}=0\neq\op B_{r+1,1...1}$. This is because it was proven in \cite{j23bgconditions} that if $\op B_{j,k_1..k_{j-1}}=0$ for any choice of $k_1..k_{j-1}\in\cc{1,2}^{j-1}$, then $\op B_{j,k_1..k_{j-1}}=0$ for all choices of $k_1..k_{j-1}\in\cc{1,2}^{j-1}$. 

Extending this to corank 2 requires determinants that in the plane reduce simply to the components of the Jacobian, 
	\begin{align}\label{Bcorank2}
		\op B^2_{1,1}&=\sfrac{\partial f_2}{\partial x_2}\;,\quad
		\op B^2_{1,2}=\sfrac{\partial f_2}{\partial x_1}\;,\quad
		\op B^2_{1,3}=\sfrac{\partial f_1}{\partial x_2}\;,\quad
		\op B^2_{1,4}=\sfrac{\partial f_1}{\partial x_1}\;,
	\end{align}
with the following. 
\begin{definition}
	If 
	\begin{align}\label{Bcon2}
		f=\op B^2_{1,1}=\op B^2_{1,2}=\op B^2_{1,3}=\op B^2_{1,4}=0
	\end{align}
	evaluated at some point $x=x_*$, then $x_*$ is a corank-2 underlying catastrophe of codimension $r\ge4$. 
\end{definition}

The underlying catastrophes are then as given by Thom's catastrophe theory, in corank 1 the cuspoids: the fold ($r=1$), cusp ($r=2$), swallowtail ($r=3$), butterfly ($r=4$), wigwam ($r=5$), 
etc.; in corank 2 the umbilics: the hyperbolic/elliptic ($r=4$), parabolic ($r=5$), symbolic ($r=6$), etc., noting that the umbilics have codimension one higher for vector fields than for Thom's potentials. 

The notion of {\it underlying catastrophes} was introduced in \cite{j22cat}; in \cite{j23bgconditions} they were related to the Thom-Boardman classification, and in \cite{jp25corank1} it was shown that these essentially employ contact equivalence to apply catastrophe theory to vector fields. First steps were made in \cite{j24cat,j25cat} extending this to corank 2, but work remains in this direction, particularly in relating them to the Thom-Boardman classification and in finding whether $\op B$ determinants exist for the umbilics of codimension $r>4$.

\section{Unfolding}\label{sec:unfold}

The unfoldings given in \cref{sec:zingo} provide parameterised families that lie transverse to the singularity set of each bifurcation class, in the manner set out below. The exercise of obtaining these unfoldings is instructive, so we go through an example for each branch (except $I$, which requires no unfolding). 

Perhaps the clearest method of unfolding a singularity is to construct a $\op K$-universal family unfolding the given singular germ, and we briefly describe the procedure below, referring the reader to \cite{arnold85,montaldi21,martinet1976deploiements} for more details. Of course, this respects only the contact equivalence class of the singularity. To extend this to obtain an `$M$-unfolding' that respects the geometric equivalence of the bifurcation from \cref{def:geome}, we need only add the condition that the singularity germ satisfies the invariant properties of each class as detailed throughout \cref{sec:zingo}. 

The idea is as follows. Given the vector field germ $f(\ve x)$, we seek its unfolding $F(\ve x,\mu)$, a family parameterised by some $\mu\in\R^r$ such that $F(\ve x,0)=f(\ve x)$. For $F$ to completely describe all possible behaviours under perturbation of the singularity, this family must lie transverse to the singularity set in the space of functions, so we first need an expression for the tangent space to the singularity set, i.e.\ the space of functions equivalent to the singularity germ.

Suppose that $g_s: \R^n\times\R \to \R^n$ is a one-parameter family, and $y_s \in \R^n$ a curve, such that the germ of $g_s$ at $y_s$ is $\op K$-equivalent to the vector field germ $f$ for sufficiently small $s$. 
This represents a locus or submanifold $(y_s,g_s)$ of singularities equivalent to $(0,f)$. 
Using \cref{def:K}, there then exists some $\Mm_s(\ve x) \in \R^{n\times n}$ and $\Phi_s:(\R^n,\ve u_0)\to(\R^n,\ve x_0)$ such that $\Mm_s(0)$ is invertible, and
\begin{equation} \label{eq:heuristicstangspace}
	g_s(\ve x) = \Mm_s(\ve x) \cdot f \bb{\Phi_s^{-1}(\ve x)}.
\end{equation}
The diffeomorphism $\Phi_s$ is such that $\Phi_s^{-1}(\ve y_s)=0$. 
We can assume that these are the identity at $s=0$, so that $\Phi_0(\ve u) =\ve u$ and $\Mm_0(\ve x) = \id$. 

Vectors tangent to this object at $s=0$ are found by differentiating with respect to $s$, 
\begin{align} \label{eq:heuristicdgdt}
	\frac{dg_s}{ds} \Big|_{s=0} (\ve x)
			& = \dot \Mm_0(\ve x) \cdot f(\Phi_0^{-1}(\ve x)) + \Mm_0(\ve x)\cdot Df(\ve x) \cdot \dot \Phi_0^{-1}(\ve x)\nonumber\\
			&= \dot \Mm_0(\ve x) \cdot f(\ve x) + Df(\ve x) \cdot \dot \Phi_0^{-1}(\ve x)\;,
\end{align}
(applying $\Phi_0(\ve u) =\ve u$ and $\Mm_0(\ve x) = \id$ to obtain the second line). 
Since $\Mm_s$ and $\Phi_s$ are arbitrary functions (up to the conditions above), the `$\op K$-tangent space' of the germ $f$ therefore has the form 
\begin{align}\label{Ktangent}
	{\op T}_{\op K} f := \{\; E \cdot f+Df \cdot X \;:\; X \in \mathcal{E}_n^n, \; E \in \mathcal{E}_n^{n \times n} \;\} \;,
\end{align}
where $\mathcal{E}_n^n$ and $\mathcal{E}_n^{n \times n}$ are the spaces of germs $\mathbb R^n\to\mathbb R^n$ and $\mathbb R^n\to\mathbb R^{n\times n}$, respectively. So we have the following, whose proof can be found in \cite{martinet1976deploiements} or \cite[Chapter 8]{arnold85}. 
\begin{lemma} \label{thm:lemma.Kversal.iff}
	An unfolding $F(x,\mu)$ of $f$ is $\mathcal{K}$-versal if and only if
	\begin{align}\label{span}
	\mathcal{E}_{n}^n = \op T_{\op K}F:= \op T_{\op K} f + \textnormal{span}_\R \left\{\frac{\p F}{\p \mu_1}\Big|_{\mu=0},\ldots,\frac{\p F}{\p \mu_r}\Big|_{\mu=0} \right\}\;.
	\end{align}
\end{lemma}

Below we demonstrate this on each branch in \cref{sec:zingo}. We first construct the $\op K$-versal unfolding of the singularity germ, then define $M$-versality as the result of imposing the invariant properties that arise from geometric equivalence. We will denote vectors in the tangent spaces as $T_f\in\mathbb \op T_{\op K}f$ and $T_F\in\mathbb \op T_{\op K}F$. 

In some cases the $\op K$-unfolding is unchanged by the $M$-invariants, as in the case of the $G$ and $Z$ branches, while a crucial distinction between $\op K$ and $M$-unfoldings occurs in the $O$ and $N$ branches. Under $\op K$-equivalence the entire $O$ branch consists merely of Morse points (generic equilibria, which from the viewpoint of {\it underlying catastrophes} are not catastrophes at all), so imposing the invariants of geometric equivalence must reveal unfoldings entirely distinct from $\op K$-equivalence. Similarly, under $\op K$-equivalence, the entire $N$ branch is indistinguishable from the $G$ branch, so the underlying catastrophes are the same, and the procedure above of `$\op K$-unfolding subject to $M$-invariants' must provide the distinct geometric unfoldings that are now familiar as the Bogdanov-Takens bifurcations. 
We shall go through these in some detail as they bring insight into the origin of the normal forms that have proven so important to dynamical systems theory.

\subsection{$G_r$ unfolding} \label{sec:Gunfold}

The generic cuspoids are the best understood of all the local bifurcations. We give their unfolding briefly using the procedure above to compare with the cases that follow. 
Starting with the germ $f=(y+q_rx^{r+1},\pm y)$ given in \cref{Gr}, the tangent space ${\op T}_{\op K}f$ from \cref{Ktangent} is spanned by vectors of the form 
\begin{align} \label{GrT}
	T_f&=	\mbox{\small$
	 \bb{\begin{array}{cc}
		a & b \\ c & d
	\end{array}} \cdot  \bb{\begin{array}{c}
		y+q_rx^{r+1} \\ \pm y
	\end{array}} 
	+
		\bb{\begin{array}{cc}
		(r+1)q_rx^r & 1 \\
		0 & \pm1
	\end{array}} \cdot \bb{\begin{array}{c}
		v \\ w
	\end{array}} 	$}\nonumber\\
	&= \bb{\begin{array}{c}
		(r+1)q_r x^r v + w + a(y+q_rx^{r+1}) \pm b y \\
		w + c(y+q_rx^{r+1}) \pm d y
	\end{array}}\;,
\end{align}
for some scalar functions $a,b,c,d,v,w:\R^2\to\R$. We then seek the simplest such functions such that $\op T_{\op K}F$ in \cref{span} (using \cref{GrT}) spans the space of all polynomials in $x,y$, and so can equal any $(g_1,g_2)$ for arbitrary $(g_1,g_2):\R^2\to\R^2$. Any missing terms are then added via the vectors $\sfrac{\partial F}{\partial\mu_i}$.

It is easy to see that if $c=d=0$ then the second component of the right-hand side of \cref{GrT} can be chosen equal to an arbitrary function $g_2$ by simply setting $w=g_2$. The first component then has the form $g_2+q_r\tilde ax^r+(a \pm b ) y$ (with $\tilde a=(r+1)v+ax$), hence it lacks any freedom to match the constant and the monomials $x,x^2,...,x^{r-1},$ to an arbitrary function $g_1$. These must therefore be added to the right-hand side to obtain an arbitrary $(g_1,g_2)$, via the vectors $\sfrac{\partial F}{\partial\mu_{i+1}}=(x^i,0)$, say, for $i=0,...,r-1$. Hence we obtain \cref{Gunfold}, 
\begin{align*}
	F(x,y,\mu_1,...,\mu_r) = \bb{\begin{array}{c}y+q_rx^{r+1} + \mu_r x^{r-1} +\cdots +\mu_2 x +\mu_1\\ \pm y\end{array}}\;,
\end{align*}
as a $\op K$-versal unfolding of $f\in G_r$.
The conditions $\det Df(0,0)=0\neq\tr Df(0,0)$ are automatically satisfied (more precisely they are satisfied at $\ve x=0$ by every $T_f\in\op T_{\op K}f$ at $\mu=0$ and hence by every $g_s|_{s=0}$), therefore this also provides the geometric unfolding. In the next section we will see how such conditions can fail to be satisfied.

\subsection{$O_1$ unfolding}\label{sec:Ounfold}

From the viewpoint of contact equivalence, the oscillatory class consists of generic equilibria, equivalent to $f=(x,y)$ with no unfolding needed (there is no contact singularity to `unfold'). So the $M$-unfolding for $O_1$ relies solely on the invariance condition of the geometric class, $\tr Df(0,0)=0$ (and the higher classes $O_r$ rely on vanishing of the Lyapunov coefficients $l_1=...=l_{r-1}=0$). 

Beginning with \cref{O3} we have the germ $f=(y+l_1x^3,-x)$. Vectors $T_f\in {\op T}_{\op K}f$ therefore take the form
\begin{align} \label{OrT}
	T_f&=
	 \bb{\begin{array}{cc}
		a & b \\ c & d
	\end{array}} \cdot  \bb{\begin{array}{c}
		y+l_1x^3 \\ -x
	\end{array}} 
	+
		\bb{\begin{array}{cc}
		3l_1x^2 & 1 \\
		-1 & 0
	\end{array}} \cdot \bb{\begin{array}{c}
		v \\ w
	\end{array}} 	\nonumber\\
	&=\bb{\begin{array}{c}
	(y+l_1x^3)a-xb  +  3l_1x^2v+w \\ (y+l_1x^3)c-xd  - v	   	
	\end{array}}
\end{align}
for some scalar functions $a,b,c,d,v,w:\R^2\to\R$. As expected, this can immediately be made to equal any function $T_f=(g_1,g_2)$, for instance by setting $a=b=c=d=0$ and $v=-g_2$, $w=g_1+3l_1x^2g_2$, hence $f$ is already $\op K$-versal. 
The vanishing trace condition, however, gives
\begin{align} \label{Otrace}
	0=\tr\sq{DT_f(0,0)}
	&=\mbox{\small$
	\tr\sq{
	 \bb{\begin{array}{cc}
		a & b \\ c & d
	\end{array}} \cdot  \bb{\begin{array}{cc}
		3l_1x^2&1 \\ -1&0
	\end{array}} 
	+
		\bb{\begin{array}{cc}
		3l_1x^2 & 1 \\
		-1 & 0
	\end{array}} \cdot \bb{\begin{array}{cc}
		\sfrac{\partial\;}{\partial x}v&\sfrac{\partial\;}{\partial y}v \\ \sfrac{\partial\;}{\partial x}w&\sfrac{\partial\;}{\partial y}w
	\end{array}} }_{(x,y)=0}	$}\nonumber\\
	&=c(0)-b(0)+\sfrac{\partial\;}{\partial x}w(0)-\sfrac{\partial\;}{\partial y}v(0)\;,
\end{align}
which will not in general be satisfied. Now we seek $a,b,c,d,v,w$, plus unfolding terms, such that $T_F=(g_1,g_2)$ for arbitrary $(g_1,g_2)$, {\it subject to} the condition \cref{Otrace}. 

Beginning with the second component of \cref{OrT}, we set $c=d=0$ and $v=-g_2$ to obtain an arbitrary $g_2$ on the right-hand side. 
We then turn to the first component, where this choice adds terms of order $x^2$ (via $3l_1x^2v$). If we attempt to make the obvious choice of $w=g_1-\cc{(y+l_1x^3)a-xb  +  3l_1x^2v}$, then the trace condition \cref{Otrace} gives
\begin{align}\label{Otrace2}
	0&=-b(0)+\sfrac{\partial\;}{\partial x}\sq{g_1-\cc{(y+l_1x^3)a-xb  +  3l_1x^2g_2}}_{0}+\sfrac{\partial\;}{\partial y}g_2(0)	\nonumber\\
	&=\sfrac{\partial\;}{\partial x}g_1(0)+\sfrac{\partial\;}{\partial y}g_2(0)
\end{align}
which will not hold for arbitrary $g_1,g_2$. This can be remedied simply by adding a vector $(\mu_1x,0)$ to the unfolding $F$, with which \cref{Otrace2} for $T_F$ becomes $0=\mu_1+\sfrac{\partial\;}{\partial x}g_1(0)+\sfrac{\partial\;}{\partial y}g_2(0)$, hence defining the parameter $\mu_1$. We therefore have 
\begin{align*}
	F(x,y,\mu_1)&=\bb{\begin{array}{c}	y+l_1x^3+\mu_1x\\-x	\end{array}}
\end{align*}
as a geometric unfolding of $f\in O_1$, consistent with the $r=1$ case of \cref{Ounfold}. Continuing with the same procedure provides the result for general $r$.

\subsection{$N_{1,2}$ unfolding}\label{sec:Nunfold}

The nilpotents involve a mixture of elements from the previous two classes, with the vanishing determinant giving a contact singularity, and the vanishing trace adding a geometric condition. 

Starting from \cref{N1} we take the germ $f= (y, x^2 \pm xy)$. 
Vectors $T_f\in {\op T}_{\op K}f$ take the form
\begin{align} \label{N1T}
	T_f&=
	 \bb{\begin{array}{cc}
		a & b \\ c & d
	\end{array}} \cdot  \bb{\begin{array}{c}
		y\\ x^2 \pm xy
	\end{array}} 
	+
		\bb{\begin{array}{cc}
		0 & 1 \\
		2x\pm y & \pm x
	\end{array}} \cdot \bb{\begin{array}{c}
		v \\ w
	\end{array}} 	\nonumber\\
	&=\bb{\begin{array}{c}
	ya+(x \pm y)xb+w	\\	yc+(x \pm y)xd+(2x\pm y)v\pm xw	   	
	\end{array}}\;.
\end{align}
This must also satisfy the vanishing trace condition, 
\begin{align} \label{Ntrace}
	0=\tr\sq{DT_f(0,0)}
	&=\mbox{\small$
	\tr\sq{
	 \bb{\begin{array}{cc}
		a & b \\ c & d
	\end{array}} \cdot  \bb{\begin{array}{cc}
		0&1 \\ 0&0
	\end{array}} 
	+
		\bb{\begin{array}{cc}
		0 & 1 \\ 0 & 0
	\end{array}} \cdot \bb{\begin{array}{cc}
		\sfrac{\partial\;}{\partial x}v&\sfrac{\partial\;}{\partial y}v \\ \sfrac{\partial\;}{\partial x}w&\sfrac{\partial\;}{\partial y}w
	\end{array}} }	$}\nonumber\\
	&=c(0)+\sfrac{\partial\;}{\partial x}w(0)\;.
\end{align}
So we seek $a,b,c,d,v,w$, plus unfolding terms, such that $T_F=(g_1,g_2)$ for arbitrary $(g_1,g_2)$, subject to the condition \cref{Ntrace}. 

For the first component of \cref{N1T} we can set $a=b=0$ and $w=g_1$ arbitrarily. The condition 
\cref{Ntrace} now becomes $0=c(0)+\sfrac{\partial\;}{\partial x}g_1(0)$. This leaves $c,d,$ and $v$ to set the second component to some arbitrary $g_2$, noting that the leading order of $c$ is already fixed as $c(0)=-\sfrac{\partial\;}{\partial x}g_1(0)$ by \cref{Ntrace}.

\begin{figure}[h!]
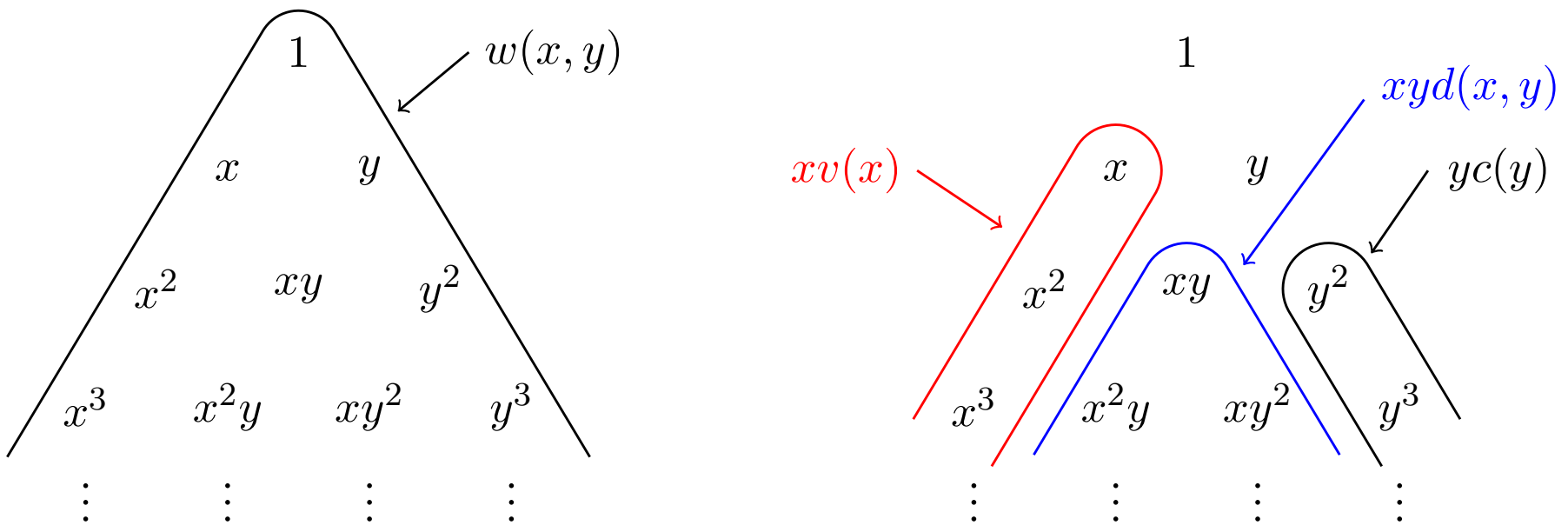

\begin{center}
	\scalebox{0.9}{
	\begin{monomialgrid}[3]
		\openwedge[10pt][20pt]{0}{0}{black}
	 \node at (1.8, 0) {\color{black}$w(x,y)$};
	 \draw[semithick, black, ->] (1.2, 0) -- (0.7, -0.5);
	\end{monomialgrid}
	\qquad
	\begin{monomialgrid}[3]
		\openloop[11pt][10pt]{0}{2}{R}{black}
	 \node at (2.2, -1) {\color{black}$yc(y)$};
	 \draw[semithick, black, ->] (1.7, -1) -- (1.3, -1.7);
		\openloop[11pt][10pt]{1}{0}{L}{red}
	 \node at (-2.4, -1) {\color{red}$xv(x)$};
	 \draw[semithick, red, ->] (-1.9, -1) -- (-1.3, -1.48);
		\openwedge[11pt][20pt]{1}{1}{blue}
	 \node at (2, -0.3) {\color{blue}$xyd(x,y)$};
	 \draw[semithick, blue, ->] (1.25, -0.4) -- (0.4, -1.8);
	\end{monomialgrid}
	}
\end{center}\vspace{-0.5cm}
\caption{\small\sf \small
	Newton diagrams for the first (left) and second (right) components of \cref{N1T}. Choosing $w=g_1$ fixes all terms under the black hull in the first component. Choosing $v=v(x)$, $c=c(y)$ and $d=d(x,y)$ fixes terms under the red, black and blue hulls in the second component (noting $c(0)$ is already fixed by the trace condition). 
	This leaves the constant and $y$ terms in the second component (right) `uncovered' to be dealt with by the unfolding. 
}\label{fig:Nwedge}
\end{figure}

A useful tool for keeping track of coefficients in such an argument is the Newton diagram in \cref{fig:Nwedge}, representing each of the monomial orders that can fall under the span of $T_f$. For the first component of $T_f$ (left diagram), choosing $w=g_1$ covers terms of all orders. For the second component (right diagram) we see that we can choose $v=v(x)$ to cover all monomials in $x$, and choose $d=d(x,y)$ to cover all terms divisible by $xy$. The coefficient $c(0)$ is already fixed, but we can choose its higher orders as $c=c(y)$ to cover all monomials in $y$ of second order and above. 
	The procedure is not unique, but one may readily confirm that alternative choices give equivalent solutions. 

	This leaves the constant and $y$ terms uncovered in the second component of $T_f$, and hence these must be dealt with by adding them to the unfolding. 
Hence we have \cref{N12unfold}, 
\begin{align*}
	F(x,y,\mu_1,\mu_2)&=\bb{\begin{array}{c}	y\\ x^2\pm xy+\mu_2y+\mu_1	\end{array}}\;,
\end{align*}
as a geometric unfolding of $f\in N_{1,2}$. The choices made above are not unique; for example, the term $\mu_2y$ can be replaced with $\mu_2x$ by making a different choice of $v,c,d$. 

It is quite easy to extend this to find the unfolding of the $\op K$-equivalence classes consisting of terms $f\sim(y,\;mx^{a+1}+nyx^b)$, but to find the geometric classes one must proceed one order at a time --- no general relation across all orders is known as yet, and the work in \cite{dumortier1991} reveals the complications of considering this by topology alone. The form of $N_{1,3}$ is as found in \cite{drs87}, and the lowest order of $N_{2,3}$ of the general case $N_{a,r}$ is studied in \cite{dumortier1991}.

\subsection{$Z_4$ and $Z_5$ unfolding}\label{sec:Zunfold}

Take the elliptic/hyperbolic umbilic germ \cref{Z1generic}, $f=(xy+\hf y^2,\hf L_1 x^2+\hf L_2 y^2)$. The hilltop cases can be treated similarly to yield the unfolding terms in \cref{Z1hillfolds}. 

Vectors $T_f\in {\op T}_{\op K}f$ take the form
\begin{align} \label{Z1T}
	T_f&=
	 \bb{\begin{array}{cc}
		a & b \\ c & d
	\end{array}} \cdot  \bb{\begin{array}{c}
		xy+\hf y^2 \\ \hf L_1 x^2+\hf L_2 y^2
	\end{array}} 
	+
		\bb{\begin{array}{cc}
		y & x+y \\
		L_1x & L_2y
	\end{array}} \cdot \bb{\begin{array}{c}
		v \\ w
	\end{array}} 	\nonumber\\
	&=\bb{\begin{array}{c}
		(xy+\hf y^2)a+\hf( L_1 x^2+ L_2 y^2)b+yv+(x+y)w \\ (xy+\hf y^2)c+\hf( L_1 x^2+ L_2 y^2)d+L_1xv+L_2yw
	\end{array}}\;.
\end{align}
Again we seek $a,b,c,d,v,w$. 
In this case there is too much interaction between the two components for the Newton diagram construction to be convenient, but the principle is the same. 

Clearly there are no constant terms in $T_f$, so these must be added via an unfolding term $(\mu_1,\mu_2)$. We can set only two of the linear terms, using $v(0)$ and $w(0)$, and in fact it is better to fix the two linear terms in the first component $yv(0)+(x+y)w(0)$, as attempting to fix either term in the second component $L_1xv(0)+L_2yw(0)$ would give solutions valid only for $L_1,L_2\neq0$. The linear terms of the second component are then fixed, and must be supplied by the unfolding via a term $(0,\mu_3x+\mu_4y)$. 

Quadratic and higher terms can then be obtained by a suitable choice of $a,b,c,d,$ and setting the linear and higher orders of $v,w$. However, in doing so one finds solutions valid only for $L_1(L_1+4L_2)\neq0$. For instance, letting $a=a_0+\sum_{i,j=1}a_{ij}x^iy^j$ etc. for $a,b,c,d,v,w$, and $T_f=\sum_{i,j=1}(s_{ij},t_{ij})x^iy^j$, then $\det\bb{\sfrac{\partial(s_{20},s_{11},s_{02},t_{20},t_{11},t_{02})}{\partial(a_{0},b_{0},c_{0},d_{0},v_{10},v_{01})}}=\sfrac1{16}L_1^2(L_1+4L_2)$, hence we can resolve the second order coefficients by fixing $(a_{0},b_{0},c_{0},d_{0},v_{10},v_{01})$, only if $L_1(L_1+4L_2)\neq0$.

Hence we have \cref{Z1unfold}, 
\begin{align*}
	F(x,y,\mu_1,\mu_2,\mu_3,\mu_4)
				&=\bb{\begin{array}{c}	
					xy+\hf y^2+\mu_1 \\ \hf L_1 x^2+\hf L_2 y^2+\mu_4y+\mu_3x+\mu_2	
				\end{array}}
\end{align*}
as a geometric unfolding of $f\in Z_{4}$.

If instead $L_1(L_1+4L_2)=0$, then we have the parabolic germ \cref{Z2generic}, which is similar but with an additional cubic term, $f=(xy+\hf y^2, \hf L_1 x^2+\hf L_2 y^2+\sfrac13x^3)$, giving
\begin{align} \label{Z2T}
	T_f&=
	 \bb{\begin{array}{cc}
		a & b \\ c & d
	\end{array}} \cdot  \bb{\begin{array}{c}
		xy+\hf y^2 \\ \hf L_1 x^2+\hf L_2 y^2+\sfrac13x^3
	\end{array}} 
	+
		\bb{\begin{array}{cc}
		y & x+y \\
		L_1x+x^2 & L_2y
	\end{array}} \cdot \bb{\begin{array}{c}
		v \\ w
	\end{array}} 	\nonumber\\
	&=\bb{\begin{array}{c}
		(xy+\hf y^2)a+\hf( L_1 x^2+ L_2 y^2+\sfrac13x^3)b+yv+(x+y)w \\ (xy+\hf y^2)c+\hf( L_1 x^2+ L_2 y^2+\sfrac13x^3)d+(L_1x+x^2)v+L_2yw
	\end{array}}\;.
\end{align}
It is not the additional cubic term that changes the unfolding, but rather the degeneracy condition $L_1(L_1+4L_2)=0$. With this it becomes impossible to span all terms of second order as we did for the hyperbolic/elliptic cases. A solution valid with this quantity vanishing requires leaving one coefficient to be covered by the unfolding, so for instance we can add some $(0,\hf\mu_5 x^2)$, along with the constant and linear coefficients of the elliptic/hyperbolic case, to obtain as a geometric unfolding of $f\in Z_{5}$ the form \cref{Z2unfold}, 
\begin{align*}
	F(x,y,\mu_1,\mu_2,\mu_3,\mu_4,\mu_5)&=\bb{\begin{array}{c}	xy+\hf y^2+\mu_1 \\ \hf L_1 x^2+\hf L_2 y^2+\sfrac13x^3+\hf\mu_5x^2+\mu_4y+\mu_3x+\mu_2	\end{array}}\;,
\end{align*}
valid for $L_2\neq0$.

\section{Closing remarks: umbilics and coupled oscillators}\label{sec:conc}

What we have presented here is not a reinvention of bifurcation theory, but a practically motivated reformulation that brings together many known ideas under the single relation of geometric equivalence. 
It is intended primarily as a methodological framework extending the underlying catastrophes of \cite{j22cat}, rather than a theory promising a complete catalogue of bifurcations. Hence we deliberately refer the proofs of topological classes to previous works where possible. This pragmatism is in part what permits us to bring the known bifurcations together into such a simple structure, described by a single relation, geometric equivalence. 
While the classification is complete to the order and dimension taken so far, we make no claim about arbitrarily high dimensions or codimensions yet, though we hope through deeper study of these explicit methods to narrow the scope of what is permitted at higher orders. This must deal, for instance, with Takens' example of the `nonstabilizable jet' \cite{takens73}. 

There are certainly connections with other theoretical approaches that we have not described, such as Golubitsky \& Schaeffer's use of Lyapunov-Schmidt reduction and `bifurcation equations' with a separation between `distinguished' and `unfolding' parameters \cite{gs84}, and with Arnold's classification of simple singularities \cite{arnold85}, where the $G$ cuspoids align with Arnold's $A$ series, and the $Z$ umbilics with the $D$ and $E$ series. 

The clearer organisation of the bifurcation classes, and new methods to identify them, may help in identifying their broader signatures in applications. In diffraction optics, for example, when scattered light develops a catastrophe the bifurcation sets determine not only the signature shape of the light caustics, but also have unique characteristic diffraction patterns \cite{berry76,j25cat}. We see here that each catastrophe in a vector field generates bifurcation classes with their own characteristic flow fields described by the normal forms in \cref{sec:zingo}. We have illustrated these in some detail for the umbilic. Further illustrations for the $G$ branch can be found in \cite{j25cat} and the $N$ branch in \cite{drs87,dumortier1991,dumortier1993}. An instructive comparison between the swallowtail $G_3$ and hyperbolic/elliptic umbilics $Z_4$, both of which involve bifurcations of 4 equilibria, can be found in \cite{j24cat,j25cat}. 

Little is known about what new classes arise in three or more dimensions, which we intend to develop in future work. Obvious cases include systems with subspaces falling into these classes, for example the fold-Hopf, which has one zero eigenvalue (class $G$) and two imaginary eigenvalues (class $O$). Their underlying catastrophes can be studied via contact equivalence, and their bifurcations then studied using geometric equivalence, both of which would go beyond existing catastrophe and bifurcation theory; with new methods available, and with multi-dimensionality dominating modern physical and biological applications, such extensions seem worth pursuing. 


We would like to dispel the idea that higher-codimension events are of less interest because they are unlikely to occur. This view was shown to be false in the early applications of catastrophes, and is woefully inadequate in modern applications. The alternative point of view is that higher codimension bifurcations are of {\it more} interest because they are organising centres of more bifurcations, the nexus of all the lower-codimension behaviours that emanate from them. Indeed the most important organising centre in a system is the point of highest codimension, and in modern technological applications with numerous dimensions and parameters these could be very high indeed.

One bifurcation class often omitted by such restrictions of codimension is that of the umbilics. These are absent from most of the dynamical systems bifurcation literature, being seemingly too exotic, perhaps because they require more than two parameters, or because they evade linear-adjoint normal form methods or `Poincar\'e normal form reductions' 
that by definition require a linear part, or perhaps because they do not arise in systems equivalent to a one-degree-of-freedom oscillator of the form $f(x,\dot x,\ddot x)=0$. 
They have made fleeting appearances that together render their persistent obscurity somewhat mysterious. 
Dumortier had already identified the general class clearly in \cite{dum77}, though without identifying them as umbilics. 
Golubitsky \& Schaeffer identified a special case up to $\op K$-equivalence, calling it a ``hilltop'' bifurcation in \cite{gs84,gs84ii}, and 
Guckenheimer used the specific example $(x^2,y^2)$ in \cite{guck73} to refute the universality of Thom's catastrophe theory. 
The example argued that the gradient field $f=\nabla U$, derived from a versal unfolding of a potential $U$, does not provide a versal unfolding of the field $f$ itself, which in fact is universal (i.e.\ provides the topological unfoldings also of all fields including non-gradient ones). 
Our classification makes the distinction between gradient fields and $K_1$-hilltops clear, and 
places the $(x^2,y^2)$ example in the specific chart of $Z_4$ given by the $K_1$-hilltop in \cref{Z1hilltops} with $K_1=1$. More generally, vector fields can take five different topologies in $Z_4$, of which gradient fields reach only three. 


The controversy over catastrophe theory's applications beyond potential systems was resolved by largely abandoning it in favour of bifurcation theory. Our framework somewhat bridges this gap. 
In short the outcome is that catastrophe theory applies to scalar functions, but also provides the {\it underlying catastrophes} of vector fields which respect the topology of their equilibria but not their flows. Geometric equivalence provides the more complete extension of catastrophes to vector fields, thus the claim in this paper's title, restoring some of catastrophe theory's intuitive geometrical beauty. We do this via explicit transformations instead of intricate normal form reductions and topological equivalences, restoring singularity germs and their unfoldings to a central role, and discovering invariants --- extensions to higher derivatives of the trace and determinant of the linearisation --- that characterise each branch and the classes within them. The catastrophes of scalar fields (or systems with a 1-dimensional centre manifold) are the cuspoids; for planar vector fields (or systems with a 2-dimensional centre manifold) these become cuspoids, umbilics, and nilpotents, and the principles set out here are ripe for extension to higher dimensions.

%
Umbilics, perhaps above other catastrophes, played a pivotal role in both catastrophe theory's formulation and its applications to fundamental physics \cite{berry77cat,berry89,nye79symbolic}, making the profound and unforeseeable step from one to several dimensions, bringing also deep links to curvature singularities in differential geometry. They may represent a similarly significant step in bifurcation theory for dynamical systems, for precisely the reasons that at first make them seem exotic. They are the `first' bifurcation encountered that requires at least a planar two-degree-of-freedom oscillator $f(x,y,\dot x,\dot y,\ddot x,\ddot y)=0$. 

This immediately points to their significance in applications, namely in the study of the coupled oscillators that are ubiquitous in mechanical and electronic control systems, and coupled neurons. They could appear, for instance, in the averaged system (see \cite{j24pedro}) of coupled Duffing oscillators. Recent papers have indeed anticipated such couplings; for instance, \cite{aps2026,mackay2013} study a model inspired by neural coupling, 
\begin{align*}
	\dot x_1&=\mu_1+x_1^2+\mu_3x_2+\eps_1x_2^2+h.o.t.\;,\\
	\dot x_2&=\mu_2+x_1^2+\mu_4x_1+\eps_2x_2^2+h.o.t.\;,
\end{align*}
in which the authors identify `coupled saddle-node' bifurcations that occur if $\mu_3\mu_4\neq0$. In fact these `coupled bifurcations' emanate from a hyperbolic umbilic point at $\mu_1=\mu_2=\mu_3=\mu_4=0$. 
We provide in \cref{sec:Ztransform} the transformation that places this in the normal form of \cref{sec:Z}, through which \cref{sec:umbilic} gives a preliminary study of its bifurcation geometry. 


\bigskip\noindent
\section*{Acknowledgements}
PCCRP is supported by the S\~{a}o Paulo Research Foundation (FAPESP), grant \#2026/04931-9
%

\bigskip

\appendix

\section{The normal form transformations in \cref{sec:zingo}}\label{sec:trans}

Below are the transformations $M=(\Phi,\psi)$ used in the proofs of the normal form germs in \cref{sec:zingo}, expressed in terms of the coefficients $a_{ij}$, $b_{ij}$, $c_{ij}$, of the series expansions of $f$, $\Psi$, and $\phi$, in \cref{fseries}-\cref{mapseries}. An exchange rule 
\begin{align}\label{swap}
	&c_{ij}\mapsto c_{ji}\;,\qquad d_{ij}\mapsto d_{ji}\;,\qquad 
	a_{ij}\leftrightarrow b_{ji}\;
\end{align}
will come in useful.

{\sf\small
For reader's use in implementing these methods, computational code verifying the transformations and invariants are available in the Python (SymPy) and Wolfram languages, provided as supplementary materials and downloadable at 
{https://github.com/mike-r-jeffrey/Underlying-catastrophes}, doi:10.5281/zenodo.24698705. 
}

\subsection{To obtain the $G$ \& $I_\pm$ $1$-jets \cref{Gjet} \& \cref{G0jet}-\cref{Ijet} from a general $f$}\label{sec:G0Itransform}

From a general vector field $f$ with expansion \cref{fseries}, assuming $Df(0,0)$ is not proportional to the identity, the transformation $Mf$ defined in \cref{trans} to obtain the 1-jet \cref{Gjet} is 
\begin{subequations}\label{G0trans}
\begin{align}
	\Phi(x,y)&=\bb{\begin{array}{c}
				c_{10}x+c_{01}y\\
				(a_{10}x+a_{01}y)c_{10}+(b_{10}x+b_{01}y)c_{01}
			\end{array}}+\ord2\;,	\\
	\psi(x,y)&=1+\ord2\;.
\end{align}
\end{subequations}
The $c_{ij}$ can be chosen arbitrarily provided 
\begin{align}\label{G0transcon}
	a_{01}c_{10}^2+(b_{01}-a_{10})c_{10}c_{01}-b_{10}c_{01}^2\neq0
\end{align}
so that \cref{mapnonsingular} holds (e.g.\ it is enough to choose $\bb{c_{10},c_{01}}=\bb{1,0}$ provided $a_{01}\neq0$ or $\bb{c_{10},c_{01}}=\bb{0,1}$ provided $b_{10}\neq0$). This transformation proves the part of \cref{thm:1jets} giving \cref{Gjet}. 

If $\op T=a_{10}+b_{01}\neq0$ then we can rescale $(x,y,t)\mapsto(x/|\op T|,y,t/|\op T|)$ to obtain \cref{G0jet}, proving \cref{thm:invG0}. 

Hence we have the $G$ branch 1-jet \cref{Gjet}, and as a corollary we obtain the $G_0$ class 1-jet \cref{G0jet} if $\op D=a_{10}b_{01}-a_{01}b_{10}\neq0$, both provided that \cref{G0transcon} holds, which can always be satisfied for some choice of $c_{ij}$ provided $Df(0,0)$ is not proportional to the identity. 
The condition \cref{G0transcon} can fail only if $a_{01}=b_{10}=0$ and $a_{10}=b_{01}$, in which case $Df(0,0)\propto\id$. In this case a simple positive time rescaling gives $\tilde f(x,y)=\pm(x,y)$, hence $f\in I_+$, as in \cref{thm:invI}.

If $\tr Df(0,0)=0$, and also $[Df(0,0)]^2=\alpha^2\id$ for some $\alpha\neq0$, then the transformation $Mf$ to obtain the 1-jet \cref{Ijet} for $I_-$ in \cref{thm:invI} is 
\begin{align}\label{Itrans}
	\Phi(x,y)&=\bb{\begin{array}{c}
				|\alpha|x\\a_{10}x+a_{01}y
			\end{array}}+\ord2\;,\qquad 
	\psi(x,y)=\frac1{|\alpha|}+\ord2\;,
\end{align}
provided $a_{01}\neq0$. If $a_{01}=0\neq b_{10}$ then we apply the exchange rule \cref{swap}. If $a_{01}=b_{10}=0$, then let $\alpha=a_{10}=-b_{01}$, and use instead 
\begin{align}\label{Itrans00}
	\Phi(x,y)&=\bb{\begin{array}{c}
				|\alpha|(x+y)\\\alpha(x-y)
			\end{array}}+\ord2\;,\qquad 
	\psi(x,y)=\frac1{|\alpha|}+\ord2\;.
\end{align}

\bigskip


\subsection{To obtain the $G$ $2$-jet \cref{G1} from a general $f$}\label{sec:Gtransform}

Provided $a_{01}\neq0$, the transformation $Mf$ defined in \cref{trans} to obtain \cref{G1} from a general field $f$ expanded as \cref{fseries} is given simply by
\begin{subequations}\label{Gtrans1}
\begin{align}
	\Phi(x,y) &= \bb{\begin{array}{l}
		 x +  \hf\bb{   \sfrac{a_{01}Q(\eta,-\chi)}{\op T^2}  + \sfrac{a_{02}\chi-2a_{11}-b_{02}}{2a_{01}}   }x^2 -\frac{a_{02}}{2a_{01}} xy   \\ 
		\bb{a_{10}x + a_{01}y + \frac{a_{01}Q(\eta,\eta)}{2\op T}x^2   - \frac{a_{02}\eta+b_{02}}{2}xy     }\frac{1}{|\op T|}  
	\end{array} }\frac{1}{a_{01}^2|\op T|^3}+ \ord3\;,\\
	\psi(x,y) &= \frac{1}{|\op T|} -\frac{a_{01}\,Q(\eta,-\chi)}{|\op T|^3}\, x+\ord3\;,
\end{align}
\end{subequations}
where $Q(u,v)$, $\chi$, and $\eta$, are as defined in \cref{Gq1}.

If $a_{01}=0$ we can use an alternative form of this that requires instead $b_{10}\neq0$, given again by \cref{Gtrans1} but subject to the exchange \cref{swap}.

If $a_{01}=b_{10}=0$ then one of $b_{01}$ or $a_{10}$ must be nonzero (since the trace $a_{10}+b_{01}\neq0$). If $b_{01}\neq0$ then we can obtain \cref{G1} with the transformation 
\begin{subequations}
\begin{align}
	\Phi(x,y) &= \bb{\begin{array}{l}
		 x + y  +  \sfrac{1}{b_{01}}\bb{(a_{20}-a_{11})xy+\sfrac14(a_{20}-a_{02}-2b_{02})y^2}  \\ 
		\sfrac{1}{|b_{01}|}\bb{b_{01}y + \hf b_{20} x^2  -  \hf b_{02} y^2}
	\end{array} }+\ord3\;,\\
	\psi(x,y) &= \sfrac{1}{|b_{01}|}(1-\sfrac{b_{11}}{b_{01}}x) +\ord3 \;,
\end{align}
\end{subequations}
and $q_1$ in \cref{Gq1} becomes instead $q_1=a_{20}/2|b_{01}|$. 
If $a_{10}\neq0$ then we use this same transformation subject to the exchange \cref{swap}.

\subsection{To obtain the $O$ 3-jet \cref{O3} from a general $f$}\label{sec:Otransform}

The transformation that obtains \cref{O3} from a general field $f(x,y)$ is fairly complicated to write explicitly (as it is for the Hopf normal form, given implicitly in e.g.\ \cite{k98} or explicitly in \cite{andronov73}). 

However, it simplifies considerably if we split it into three stages all of the form \cref{trans} taken one order at a time: we first obtain the 1-jet (the linearisation), then the 2-jet (in which all new terms can be made to vanish entirely), then perform a third transformation to obtain the crucial 3-jet.

Assuming $\tr(Df(0,0))=a_{10}+b_{01}=0$, we apply three changes of variable in sequence via the transformation law \cref{trans}. 

First, from a general $f$ expanded as in \cref{fseries}, to obtain the Jacobian {\tiny$\bb{\begin{array}{cc}\!\!0&\!\!1\!\!\\\!\!-\delta&\!\!0\!\!\end{array}}$}, apply $(x,y)\mapsto\phi_{(1)}(x,y)$ with
\begin{align}\label{Otrans1}
	\phi_{(1)}(x,y)&=\bb{\begin{array}{c}
		x  \\ 
		-b_{01} x + a_{01} y  
	\end{array} }  + \ord2	\;,
\end{align}
with $\delta=-b_{01}^2-a_{01}b_{10}>0$. Denoting the coefficients of the resulting function as $(\bar a_{ij},\bar b_{ij})$, to make the second-order terms vanish we then apply the near-identity transformation $(x,y)\mapsto\phi_{(2)}(x,y)$ with
\begin{align}\label{Otrans2}
	\phi_{(2)}(x,y)&=\bb{\begin{array}{l}
		x  - \frac{\bar b_{20}+2(\bar a_{11}+\bar b_{02})\delta}{6\delta} x^2 + \frac{\bar a_{20}+\bar b_{11}-\bar a_{02}\delta}{3\delta} xy - \frac{2\bar b_{20}-(2\bar a_{11}-\bar b_{02})\delta}{6\delta^2} y^2  \\ 
		y + \frac{\bar a_{20}-2\bar b_{11}+2\bar a_{02}\delta}{6} x^2 + \frac{\bar b_{20}-(\bar a_{11}+\bar b_{02})\delta}{3\delta} xy + \frac{2\bar a_{20}+2\bar b_{11}+\bar a_{02}\delta}{6\delta} y^2 
	\end{array} }+\ord3\;.
\end{align} 
Now denote the coefficients of the resulting function as $(\bar{\bar a}_{ij},\bar{\bar b}_{ij})$.

From here we can seek either the form \cref{O3} or the Hopf normal form; we give only the former here. To make all but the $x^3$ term in the first row vanish, apply the near-identity transformation $(x,y)\mapsto\phi_{(3)}(x,y)$ and a time rescaling via \cref{trans} with
\begin{subequations}\label{Otrans3}
\begin{align}
	\phi_{(3)}(x,y)&=\bb{\begin{array}{l}
		 x  -\frac{\bar{\bar b}_{21}+(\bar{\bar a}_{12}+\bar{\bar b}_{03})\delta}{6\delta}x^2y-\frac{\bar{\bar b}_{30}-3\bar{\bar a}_{21}\delta}{12\delta^2}xy^2-\frac{2\bar{\bar b}_{21}+(\bar{\bar b}_{03}-\bar{\bar a}_{12})\delta}{12\delta^2}y^3  \\ 
		 \sfrac1{\sqrt\delta}y  +\frac{\bar{\bar b}_{30}}{6\delta^{3/2}}x^2y+\frac{2\bar{\bar b}_{21}-(\bar{\bar a}_{12}+\bar{\bar b}_{03})\delta}{12\delta^{3/2}}xy^2+\frac{\bar{\bar b}_{30}+3(\bar{\bar a}_{21}+\bar{\bar b}_{12})\delta+\bar{\bar a}_{03}\delta^2}{24\delta^{5/2}}y^3
	\end{array} }+\ord4	\;,\\
		\psi&=\sfrac1{\sqrt\delta} + \sfrac{\bar{\bar b}_{30}+(\bar{\bar b}_{12}-\bar{\bar a}_{21})\delta-\bar{\bar a}_{03}\delta^2}{8\delta^{5/2}} y^2 + \ord4		\;.
\end{align} 
\end{subequations}
Hence the overall coordinate transformation is $x\mapsto\Phi(x)=\phi_{(3)}\circ\phi_{(2)}\circ\phi_{(1)}(x)$, and overall we apply $\tilde f=Mf$ via 
${\bar f}=D\phi_{(1)}(\phi_{(1)}^{-1}(y)) { f}(\phi_{(1)}^{-1}(y))$, then 
$\bar{\bar f}=D\phi_{(2)}(\phi_{(2)}^{-1}(y)) {\bar f}(\phi_{(2)}^{-1}(y))$, and lastly 
$\tilde f=\psi\cdot D\phi_{(3)}(\phi_{(3)}^{-1}(y)) \bar{\bar f}(\phi_{(3)}^{-1}(y))$, giving \cref{O3}.

\bigskip

For added geometric insight, let us write here the expression \cref{lyapab} for the first Lyapunov coefficient in a more general form. Letting $f=\mbox{\scriptsize$\bb{\begin{array}{c}\!\!F\!\!\\\!\!G\!\!\end{array}}$}$ and using the notation $\partial_{x}\equiv\sfrac{\partial\;}{\partial x}$ and $F_x\equiv\sfrac{\partial\;}{\partial x}F(0,0)$, etc., we can write
	\begin{align}\label{lyap}
		l_1
		&= \frac1{6\sqrt\delta F_y}\bb{Q_3 -\frac{1}{\delta}Q_2}\;,
	\end{align}
where
	\begin{align}
		Q_3
			&=\bb{F_y\partial_{xx}-G_{x}\partial_{yy}+2G_{y}\partial_{xy}}(F_x+G_y)\;,\nonumber\\ 
		Q_2&=
		\bb{\partial_y\nabla\cdot (F,G)} \bb{  \nabla G\cdot B\cdot A  +  G_y(\nabla F_x\times\nabla G) } \\&\;\;\; 
    		+ \bb{\partial_x\nabla\cdot (F,G)} \bb{  \nabla F\cdot B\cdot A  + F_x(\nabla G_y\times\nabla F)  } \;, \nonumber
		%
	\end{align}
with 
	\begin{align}
		\delta&=F_{x}G_{y}-F_{y}G_{x}\;,\nonumber\\
		B&=\bb{\begin{array}{ccc}F_{xx}&F_{xy}&F_{yy}\\G_{xx}&G_{xy}&G_{yy}\end{array}}\;,\nonumber
		\qquad A=\bb{\begin{array}{c}-F_{y}\\F_{x}\\G_{x}\end{array}}\;,
	\end{align}
	and where all derivatives are calculated at $x=y=0$.

\subsection{To obtain the $N$ 2-jet \cref{Nr2} from a general $f$}\label{sec:Ntransform}

The transformation to obtain \cref{Nr2} is 
\begin{subequations}\label{N1trans}
\begin{align}
	\Phi(x,y) &= \bb{\begin{array}{l}
		 	x-\frac{a_{10}a_{02}+a_{01}(2a_{11}+b_{02})}{4a_{01}^2}x^2-\sfrac{a_{02}}{2a_{01}}xy  \\ 
			a_{10}x+a_{01}y+\sfrac{a_{01}a_{20}-a_{10}(2a_{11}+b_{02})}{2a_{01}}x^2-\sfrac{a_{10}a_{02}+a_{01}b_{02}}{2a_{01}}xy
	\end{array} }+ \ord3\;,\\
	\psi(x,y) &= 1+\ord3\;,
\end{align}
\end{subequations}
assuming $a_{01}\neq0$ (otherwise apply the exchange \cref{swap}), 
and the invariants are
\begin{align}
	m_1&=\hf\cc{
			a_{20} a_{10}a_{01}^2  -2a_{11}a_{10}^2a_{01}  +a_{02}a_{10}^3
			+ b_{20} a_{01}^3  -2b_{11}a_{10}a_{01} ^2  +b_{02}a_{10}^2a_{01}
			}/a_{01}^2		\;,\nonumber\\
		&=\hf a_{01}Q(\eta,\eta)	\;,\nonumber\\
	n_1&=\cc{a_{01}(a_{20}+b_{11})-a_{10}(a_{11}+b_{02})}/a_{01}		\;,
\end{align}
where $Q_{\eta\xi}$ is the function defined in \cref{Gq1} in \cref{sec:G}. These are invariants of the map $M$ given by \cref{trans} with \cref{N1trans}, hence the fields $Mf$ and $M^2f$ have the same form \cref{N1} with the same coefficients $m_1,n_1$.

\subsection{To obtain the $Z$ 2-jets \cref{Z1}, \cref{Z1generic}, \cref{Z1hilltops}, \cref{Z1bad} from a general $f$}\label{sec:Ztransform}

Since this case is almost unknown in bifurcation theory, and its geometry is more involved, we give the steps to obtain these transformations in more detail. 

With the assumption $Df(0,0)=0$, and letting $\lambda=c_{01}/c_{10}$ and $\rho=d_{10}/d_{01}$, we find that $\tilde f$ under the transformation \cref{trans} with mappings
\begin{subequations}\label{Ztrans}
\begin{align}
	\Phi(x,y)&=\bb{\begin{array}{l}
		(x + \lambda y)c_{10} \\ 
		(\rho x + y) d_{01} 
	\end{array} }+...\;,\\
	\psi(x,y) &= \psi_0+\ord2\;,
\end{align}
\end{subequations}
can be written as
\begin{align}\label{ZWfull}
	\tilde f&=\frac{\psi_0}{(1-\lambda\rho)^2}\bb{\begin{array}{c}
		\sfrac{W_1(\lambda,\rho)}{2c_{10}}x^2-\sfrac{W_2(\lambda,\rho)}{d_{01}}xy+\sfrac{c_{10} W_3(\lambda,\rho)}{2d_{01}^2}y^2\\
		\sfrac{d_{01}W_4(\lambda,\rho)}{2c_{10}^2}x^2-\sfrac{W_5(\lambda,\rho)}{c_{10}}xy+\sfrac{W_6(\lambda,\rho)}{2d_{01}}y^2
	\end{array}}+...
\end{align}
in terms of the functions $W_i$ defined in \cref{Wfun}. As usual, $c_{ij},d_{ij}$, are the coefficients of the transformations \cref{mapseries}, and $a_{ij},b_{ij}$, are the coefficients of the expansion of $f$ as in \cref{fseries}. 

First observe that the condition $\det V=(\lambda\rho-1)^3\neq0$ after \cref{Wfun} corresponds to the first condition in \cref{mapnonsingular} for the transformation to be nonsingular, since $\lambda\rho-1=\sfrac{c_{01}d_{10}-c_{10}d_{01}}{c_{10}d_{01}}$ by definition.

We can now choose the quantities $c_{10},d_{01},\lambda,\rho$, to simplify \cref{ZWfull}. We can make one diagonally opposite pair of the $W$ functions in \cref{ZWfull} vanish --- pairs with the same order of $c_{10}$ or $d_{01}$ --- by an appropriate choice of $\lambda,\rho$. The simplest route is to notice that $W_1(\lambda,\rho)-W_5(\lambda,\rho)=h(\rho)(1-\lambda\rho)$, where $h(\rho)=a_{20}+b_{11}-(a_{11}+b_{02})\rho$, and to solve $h(\rho)=0$ for $\rho$ and then $W_1(\lambda,\rho)=0$ for $\lambda$, hence satisfying \cref{Wdgroots} and giving 
	\begin{align}\label{Wdg}
			\rho&= \frac{a_{20}+b_{11}}{a_{11}+b_{02}}\;,\qquad 
			\lambda= -\frac{a_{20}-2a_{11}\rho+a_{02}\rho^2}{b_{20}-2b_{11}\rho+b_{02}\rho^2}\;.
	\end{align}
If the denominators of $\rho$ or $\lambda$ vanish then one achieves the same results by exchanging $(a_{ij},b_{ij})\mapsto(b_{ji},a_{ji})$. 
We can then use $c_{10},d_{01}$ to normalise two coefficients of \cref{ZWfull}. We choose to normalise the remaining coefficients in the first row of \cref{ZWfull} by setting
\begin{align}\label{Zcoeffs01}
	(c_{10},d_{01})=\frac{\psi_0}{(1-\lambda\rho)^2}\bb{\frac{(W_2(\lambda,\rho))^2}{W_3(\lambda,\rho)},\;-W_2(\lambda,\rho)}\;.
\end{align} 
The result is \cref{Z1generic}, and provides the quantities $L_1,L_2$, given in \cref{L1L2W}. The quantities $L_1,L_2,$ are invariant under the transformation $f\mapsto Mf$ given by \cref{trans} with \cref{Ztrans} and \cref{Zcoeffs01}, except when the 2-jet is divergence-free (so that $L_2=-1$), which is dealt with below. 

This result clearly also assumes $W_2(\lambda,\rho)W_3(\lambda,\rho)\neq0$ and $\lambda\rho\neq1$. 
If $W_3(\lambda,\rho)=0$ or $W_2(\lambda,\rho)=0$, we can choose instead
\begin{align}\label{Zcoeffshill1}
	(c_{10},d_{01})=\frac{\psi_0}{(1-\lambda\rho)^2}\bb{\abs{W_4(\lambda,\rho)W_6(\lambda,\rho)}^{1/2},\;\sigma_w W_6(\lambda,\rho)}\;,
\end{align} 
where $\sigma_w =\sign{W_4(\lambda,\rho)W_6(\lambda,\rho)}$. 
This gives the cases in \cref{Z1hilltops}, namely the $K_1$-hilltop if $W_3(\lambda,\rho)=0\neq W_2(\lambda,\rho)$, and the $K_2$-hilltop if $W_2(\lambda,\rho)=0\neq W_3(\lambda,\rho)$. 
The quantities $K_1$ and $K_2$ obtained are 
	\begin{align}\label{K1K2W}
		K_1&=-\frac{W_2(\lambda,\rho)}{W_6(\lambda,\rho)}\sigma_w  \;,\quad
		K_2=\frac{W_3(\lambda,\rho)|W_4(\lambda,\rho)|^{1/2}}{|W_6(\lambda,\rho)|^{3/2}} \;,
	\end{align} 
	$K_1$ and $|K_2|$ are invariant under the transformation $f\mapsto Mf$ given by \cref{trans} with \cref{Ztrans} and \cref{Zcoeffshill1}. 

These two conditions: (K1) $W_3(\lambda,\rho)=0\neq W_2(\lambda,\rho)$, and (K2) $W_2(\lambda,\rho)=0\neq W_3(\lambda,\rho)$, define families with specific geometries:

- (K1) The condition $W_3(\lambda,\rho)=0\neq W_2(\lambda,\rho)$ occurs when the direction of $j^2f$ on $\Xi$ (defined in \cref{thm:Z}) aligns with one of the rays of $f$ through the origin. Applying the analysis of \cref{sec:Zdisc} to the field \cref{Z1}, we find that its rays satisfy the cubic $\omega\dot\mu/\mu^2=K_1\omega+\hf K_2=\hf\omega(L_1\omega^2+L_2)$. If $W_3(\lambda,\rho)=0$ then $K_2=0$ by \cref{K1K2W}; indeed, the cubic has a root $\omega=0$ if and only if $K_2=0$, in which case one of the rays is $(x(t),y(t))=(0,1)\mu(t)$ along the $y$-axis, which aligns with the field $f|_\Xi=(0,1)\hf L_1x^2$ (assuming $L_2\neq-K_1$ which would be the divergence-free case). Geometric equivalence preserves this alignment (since the 2-jet of $Mf$ is $\psi_0A\,j^2f(A^{-1}\ve x)$ with $A=D\Phi(0)$, so $M$ maps $\Xi$ to $\Xi$ and rays to rays), giving the $K_1$-hilltop germ in \cref{Z1hilltops}. 

- (K2) The condition $W_2(\lambda,\rho)=0\neq W_3(\lambda,\rho)$ occurs when $\det(Df)=0$ on $\Xi$, making $Df$ nilpotent there ($Df\neq0$ on $\Xi\setminus\{0\}$, since $L_1\neq0$). Again taking \cref{Z1}, we have $\det(Df)|_\Xi=-K_1L_1x^2$. If $W_2(\lambda,\rho)=0$ then $K_1=0$ by \cref{K1K2W} (assuming $\lambda\rho\neq1$), so $\det(Df)=0$ on $\Xi$, and since $\tr Df=0$ on $\Xi$ by definition, $Df$ is nilpotent there. Again geometric equivalence preserves this, giving the $K_2$-hilltop germ in \cref{Z1hilltops}.

A field whose 2-jet is divergence-free ($a_{20}+b_{11}=a_{11}+b_{02}=0$) is an exceptional case. Then $W_1-W_5\equiv W_2-W_6\equiv0$, so $\rho$ is left undetermined by \cref{Wdg}, while $L_2=-1$ by \cref{L1L2W}, and different choices of $\rho$ give different normal forms. With $\lambda$ from \cref{Wdg}, $W_3\propto(1-\lambda\rho)\,Y_3(\rho)$ where $Y_3$ is a cubic polynomial, so taking $\rho$ at a real root of $Y_3$ and applying \cref{Zcoeffshill1} gives the $K_1$-hilltop $(\mp xy,\hf x^2\pm\hf y^2)$, with $K_1=-\sigma_w $. Any other $\rho$ (avoiding the finitely many roots of $(1-\lambda\rho)W_2W_3$) gives \cref{Z1generic} with $L_2=-1$ and
$$
	L_1={Y_3^2}/{Y_2^3}\;,\qquad L_1-4=-\det S\,{Y_1^2}/{Y_2^3}\;,
$$
where $Y_1$ is a cubic and $Y_2$ a quadratic in $\rho$ with discriminant $-\det S$, so by continuity $L_1$ sweeps out all of $(0,4)$ if $\det S>0$, and all of $(-\infty,0)\cup(4,\infty)$ if $\det S<0$. The elliptic divergence-free 2-jets therefore form a single geometric class of elliptic stars, represented by $(xy,\hf x^2-\hf y^2)$ or by any generic germ with $L_2=-1$ and $L_1\in(0,4)$; likewise the hyperbolic ones form a single class of hyperbolic lemons, represented by $(-xy,\hf x^2+\hf y^2)$ or by any generic germ with $L_2=-1$ and $L_1\notin[0,4]$.

If the 2-jet of $f$ is not divergence-free, then it has a zero-divergence line $\Xi$ through the origin. If that line is invariant under the flow of $j^2f$, this presents a degeneracy that obstructs the transformations above. This condition of `invariance of the zero-divergence line' can be expressed as $j^2\sq{f\cdot\nabla(\nabla\cdot f)}_\Xi=0$, and a straightforward calculation shows that it corresponds to the condition $\lambda\rho=1$. 
In this case we seek a different value for $\lambda$, which we denote $\lambda'$, such that $W_1(\lambda',\rho)=W_5(\lambda',\rho)$ and $W_2(\lambda',\rho)=0$. The solution for $\rho$ is as in \cref{Wdg}, while $\lambda'$ is given by
\begin{align}\label{divlambda}
	\lambda'=\frac{a_{02}\rho-a_{11}}{b_{20}-b_{11}\rho}\rho\;.
\end{align}
(For the germ \cref{Z1bad} itself this gives $\lambda'=0^2/0$ but returning to $W_1=W_5$, $W_2=0$, shows that the root is then actually $\lambda'=0$). 
Then $\nabla\cdot \tilde f\propto y$, so the zero-divergence line $\Xi$ is $y=0$, and $\tilde f$ is tangent to it, implying $W_4(\lambda',\rho)=0$. Finally we set $c_{10},d_{01}$ as 
	\begin{align}\label{Zcoeffsbad}
	(c_{10},d_{01})=\frac{\psi_0}{(1-\lambda'\rho)^2}\bb{W_1(\lambda',\rho),\;W_6(\lambda',\rho)}\;,
	\end{align} 
	to normalise the remaining coefficients to give the form \cref{Z1bad}, with $K_3$ given by
	\begin{align}\label{K3W}
		K_3=\frac{W_1(\lambda',\rho)W_3(\lambda',\rho)}{(W_6(\lambda',\rho))^2} \;.
	\end{align} 

\bigskip

For the example of the oscillator in \cref{sec:conc}, 
the transformation $\Phi$ from \cref{Ztrans} becomes
\begin{align}
	  \Phi(x,y)&=\frac{2\eps_2(\eps_2-\eps_1)}{\eps_1+2\eps_2^2+\eps_2^3}
 			 \bb{\begin{array}{l}
			 \bb{(1+\eps_2)\eps_2x-(\eps_2^2+\eps_1)y}\sfrac{\eps_2}{\eps_1-\eps_2^3}\\ 
			 x+\eps_2y
			 \end{array}}+...
\end{align}
and the invariants are
\begin{align*}
	&L_1=\frac{(\eps_1-\eps_2^3)^2}{\eps_2^3(\eps_2-\eps_1)}\;,\qquad L_2=\frac{(1+\eps_2)(\eps_1+\eps_2^2)}{\eps_2(\eps_2-\eps_1)}\;,
\end{align*}
obviously for $\eps_1\neq\eps_2$, $\eps_2\neq0$.

\subsection{Summary of invariants}\label{sec:inv}

A summary of the invariants from \cref{sec:zingo} is given in \cref{tab:inv}. 

\begin{table}[h!]
\centering\footnotesize
\renewcommand{\arraystretch}{1.3}
\begin{tabular}{llll}
\hline
Quantity & Normal form & Multiplier under $M$ & What is invariant?\\
\hline
$\op T$ 	& $(y,\,-\op D x+\op T y)$ 			& $\psi_0$ & sign\\
$\delta=\op D/\op T^2$ & $(y,\,-\delta x\pm y)$ 	& $1$ & value\\
$q_1$ 	& $(y+q_1x^2,\,\pm y)$ 			& $\psi_0^5\,c_{10}\,(c_{10}\pm c_{01})^2/(\det D\Phi_0)^2$ & vanishing only\\
$q_r$ 	& $(y+q_rx^{r+1},\,\pm y)$ 		& $k^{-r}$ for $\Phi=k\id$ & vanishing; sign if $r$ is even\\
$l_1$ 	& $(y+l_1x^3,\,-x)$ 				& $1/(c_{10}^2+c_{01}^2)$ & sign\\
$m_1,\;n_1$ & $(y,\,m_1x^2+n_1xy)$ 		& $\psi_0^2/c_{10},\;\;\psi_0/c_{10}$ & vanishing only\\
$m_1n_1$ & $(y,\,m_1x^2+n_1xy)$ 			& $\psi_0^3/c_{10}^2$ & sign\\
$\det S$ 	& \cref{Z1} 					& $\psi_0^4/(\det D\Phi_0)^2$ & sign\\
$L_1,\;L_2$ & $(xy+\hf y^2,\,\hf L_1x^2+\hf L_2y^2)$ & $1$ & value\\
$K_1$ 	& $(K_1xy,\,\hf x^2\pm\hf y^2)$ 	& $1$ & value\\
$K_2$ 	& $(\hf K_2y^2,\,\hf x^2\pm\hf y^2)$ 	& $\operatorname{sign}(d_{01}\det D\Phi_0)$ & modulus $|K_2|$\\
$K_3$ 	& $(\hf x^2+\hf K_3y^2,\,-xy+\hf y^2)$ & $1$ & value\\
\hline
\end{tabular}
\smallskip
\caption{\small\sf 
For each of the quantities invariant under the specific $M$ transforms given above, we show what property of them remains invariant under an arbitrary $M=(\Phi,\psi)$, where $D\Phi_0=D\Phi(0,0)$, $c_{ij},d_{ij},$ are the coefficients in \cref{mapseries}, and $\psi_0=\psi(0,0)>0$. The vanishing of each quantity (whether or not it is zero) is invariant, and in some cases its sign. For $q_r$ the result is only for a scaling $\Phi=k\id$ since a formula for $q_r$ has not yet been derived. Recall that $L_1$ is not determined for divergence-free 2-jets.}
\label{tab:inv}
\end{table}

{\small
\bibliography{../../../grazcat}
\bibliographystyle{plain} 
}

\end{document}